\documentclass[leqno,12pt]{article}
\usepackage{ulem}
\usepackage[dvipsnames]{xcolor}
\usepackage{tikz}
\usepackage{amssymb, ulem}
\usepackage{euscript}
\usepackage{paralist}
\usepackage{mathrsfs} %%% Nice caligraphic fonts
\usepackage[latin1]{inputenc}
\usepackage{amsmath}
\usepackage{amsthm}
\usepackage{amsfonts}
\usepackage{mathabx}%%%Allows to use ``\widecheck''
\usepackage{enumerate}
\usepackage{constants}
\usepackage{CJK} %%% Permet d'inserer des mots chinois
\usepackage{ulem} %%% Permet de barrer un texte avec "\sout"
\usepackage{bm} %%% Greek letters (and others) in boldface

 \usepackage{graphicx}% Include figure files
 \usepackage{float} %Pour fixer l'endroit du dessin avec [H]

 \usepackage[colorlinks = true, linkcolor = blue, urlcolor  = blue, citecolor = blue, anchorcolor = blue]{hyperref} %%Allows to give details of referred items

\usepackage[labelfont=bf,font=it]{caption}

\usepackage{pgf,tikz}
\usepackage{mathrsfs}
\usetikzlibrary{arrows}
\usetikzlibrary{shapes}
\usetikzlibrary{backgrounds}
\evensidemargin\oddsidemargin
\definecolor{vio}{rgb}{.5,.1,.5}
\definecolor{grey}{rgb}{.5,.5,.5}
\definecolor{cTD}{rgb}{.9,0.5,0}
\definecolor{mycolor}{rgb}{.6,0,.8}

\def\thesection{\arabic{section}}
\renewcommand{\theequation}{\thesection.\arabic{equation}}

\newtheorem{theorem}{Theorem}[section]
\newtheorem{lemma}[theorem]{Lemma}
\newtheorem{proposition}[theorem]{Proposition}
\newtheorem{corollary}[theorem]{Corollary}

\newtheorem{conjecture}[theorem]{Conjecture}

\newtheorem{fact}[theorem]{Fact}
\newtheorem{definition}[theorem]{Definition}
\theoremstyle{definition}   % text in "Roman"

\newcommand{\eqnsection}{
\renewcommand{\theequation}{\thesection.\arabic{equation}}
    \makeatletter
    \csname  @addtoreset\endcsname{equation}{section}
    \makeatother}
\eqnsection
\def\e{{\mathbb E}}
\def\p{{\mathbb P}}
\def\P{{\mathbb P}}
\def\E{{\mathbb E}}
\def\ee{\mathrm{e}}
\def\d{\mathrm{d}}
\newcommand{\parenthezises}[1]{\arabic{#1}}
\newconstantfamily{num}{
symbol=n,
format=\parenthezises,
reset={section}
}
\newconstantfamily{epsi}{
symbol=\delta,
format=\parenthezises,
reset={section}
}
\newconstantfamily{kst}{
symbol=\mathtt{C},
format=\parenthezises,
reset={section}
}

\begin{document}
\baselineskip=19pt

%%%%%%%%%%%%%% Beginning of the text
%%%%%%%%%%%%%%
%%%%%%%%%%%%%%
%%%%%%%%%%%%%%
%%%%%%%%%%%%%%
%%%%%%%%%%%%%%
%%%%%%%%%%%%%% Beginning of the text

 \vglue30pt

\centerline{\large\bf The decay rate of the sustainability probability}

\medskip

\centerline{\large\bf of critical Derrida--Retaux systems}

\bigskip
\bigskip

\centerline{by}

\medskip

\centerline{Elie A\"{i}d\'ekon\footnote{\scriptsize School of Mathematical Sciences, Fudan University, 200433 Shanghai, China.
Email: aidekon@fudan.edu.cn},
Xinxing Chen\footnote{\scriptsize School of Mathematical Sciences, Shanghai Jiaotong University, 200240 Shanghai, China.
Email: chenxinx@sjtu.edu.cn Partially supported by NSFC grant No.~12271351.},
Yueyun Hu\footnote{\scriptsize LAGA, Universit\'e Sorbonne Paris Nord, 93430 Villetaneuse,
France.
Email: yueyun@math.univ-paris13.fr},
Zhan Shi\footnote{\scriptsize State Key Laboratory of Mathematical Sciences, AMSS Chinese Academy of Sciences, 100190 Beijing, China.
Email: shizhan@amss.ac.cn}}

\bigskip

\bigskip

{\leftskip=1.8truecm \rightskip=1.8truecm \baselineskip=15pt \small

\noindent{\slshape\bfseries Summary.} We study the sustainability probability of the critical Derrida--Retaux model. It was conjectured (\cite{collet-eckmann-glaser-martin}, \cite{derrida-retaux}, \cite{bmxyz_questions}) that this probability should be equivalent to $\frac{c_0}{n^2}$ when the number of iteration steps $n$ goes to infinity, where $c_0\in (0, \, \infty)$ is an explicit constant. We prove, upon an appropriate integrability assumption on the initial distribution of the system, that the probability in question lies in $[\frac{c_1}{n^2}, \, \frac{c_2}{n^2}]$ for all $n\ge 1$, where $0<c_1\le c_2<\infty$ are constants.

\medskip

\noindent{\slshape\bfseries Keywords.} Derrida--Retaux system, sustainability probability, critical behaviour.

\medskip

\noindent{\slshape\bfseries 2020 Mathematics Subject
Classification.} 60J80, 82B27.

} %%%%%% End of narrower

\bigskip
\bigskip

\noindent {\bf Statement:} Neither the work, nor its writing, has relied on any AI assistance.

\section{Introduction}

\subsection{The model and the main result}

The depinning transition in presence of impurities, or the disordered Poland--Scheraga model, gives a simple setting for phase transitions and critical phenomena. Its study has a rich literature in mathematics and in physics. For more details and references, we refer to Forgacs et al.~\cite{luck}, Derrida et al.~\cite{derrida-hakim-vannimenus}, as well as the monographs by Giacomin~\cite{giacomin}--\cite{giacomin_stf} and by den Hollander~\cite{denHollander}. We study the Derrida--Retaux model; it is a simplified model for the depinning problem on the hierarchical lattice in the limit of strong disorder, formulated as a non-linear max-type random recursive system for probability distributions on the one-dimensional non-negative lattice. The model, despite its surprisingly simple form, is expected to inherit the essential critical phenomena (such as the infinite-order phase transition of the Berezinskii--Kosterlitz--Thouless type), and presents many interesting mathematical problems. 

Let $m\ge 2$ be a fixed integer; we consider a sequence of non-negative random variables $(X_n, \, n\ge 0)$ such that for $n\ge 0$,
\begin{equation}
    X_{n+1} \; {\buildrel \mathrm{law} \over =} \; (X_{n,1} + \cdots + X_{n,m} -1)^+ \, ,
    \label{DR_def}
\end{equation}

\noindent where ``$\, {\buildrel \mathrm{law} \over =} \,$" stands for identity in distribution, and $X_{n,i}$, $1\le i\le m$, are independent copies of $X_n$. We are interested in the individual distribution of each random variable $X_n$, and more specifically, in the distribution of $X_n$ when $n$ is sufficiently large.

Non-linear random recursive equations occur frequently in probability theory. .
In their seminal paper~\cite{aldous-bandyopadhyay}, Aldous and Bandyopadhyay listed several classes of max-type random recursions. We mention that the recursion in \eqref{DR_def} first appeared in Collet et al.~\cite{collet-eckmann-glaser-martin2} as a spin glass model with random coupling, 
and that this very recursion also served as a parking scheme, in which the parameter $m$ can even be a random variable (which corresponds to a Galton--Watson tree, while the fixed parameter $m$ leads to a parking scheme on a rooted regular tree), as in Goldschmidt and Przykucki~\cite{goldschmidt-przykucki}.

We assume that $X_0$ takes values in $\{ 0, \, 1, \, 2, \, \ldots\}$, with $\p(X_0 \ge 2) >0$ and $\e(X_0) <\infty$. Then for any $n\ge 0$, $X_n$ also satisfies these properties. Since $\sum_{i=1}^m X_{n,i} -1 \le (\sum_{i=1}^m X_{n,i} -1)^+ \le \sum_{i=1}^m X_{n,i}$, it follows from \eqref{DR_def} that for $n\ge 0$,
$$
m\, \e(X_n) -1 \le \e(X_{n+1}) \le m \, \e(X_n) \, .
$$

\noindent In other words, $n\mapsto \frac{\e(X_n) - \frac{1}{m-1}}{m^n}$ is non-decreasing, whereas $n\mapsto \frac{\e(X_n)}{m^n}$ is non-increasing. Consequently,
\begin{equation}
    F_\infty
    :=
    \lim_{n\to \infty} \! \uparrow \! \frac{\e(X_n) - \frac{1}{m-1}}{m^n}
    =
    \lim_{n\to \infty} \! \downarrow \! \frac{\e(X_n)}{m^n}
\in [0, \, \infty) \, ,
    \label{free_energy}
\end{equation}

\noindent exists, and is referred to as the {\it free energy} of the system.

It is convenient to present the system in a parametric setting, by writing
$$
P_{X_0} = p \, P_{X_0^*} + (1-p) \delta_0 \, ,
$$

\noindent where $p\in [0, \, 1]$ is a parameter, $X_0^*>0$ is a random variable taking values in $\{1,2,\ldots\}$, and we write $P_\xi$ for the law of any random variable $\xi$, and $\delta_0$ for the Dirac measure at $0$. For the free energy $F_\infty$ defined in \eqref{free_energy}, we write $F_\infty(p)$ to insist on its dependence in $p$. It is clear that $p\mapsto F_\infty(p)$ is non-decreasing, so we can define the critical value $p_c$ for $p$:
\begin{equation}
    p_c
    :=
    \inf\{ p\in [0, \, 1]: \, F_\infty(p)>0\}
    =
    \sup\{ p\in [0, \, 1]: \, F_\infty(p)=0\}
    \label{pc}
\end{equation}

\noindent with the convention that $\inf\emptyset:=1$ and $\sup\emptyset:=0$. Remarkably, the exact value of $p_c$ was determined.

\medskip

\begin{theorem}
\label{t:CEGM}

 {\bf (Collet et al.~\cite{collet-eckmann-glaser-martin})} Let $p_c$ be as in \eqref{pc}. We have
 $$
 p_c = \frac{1}{1+ \e[((m-1)X_0^* - 1)m^{X_0^*}]}
 \in [0, \, 1)\, .
 $$

\end{theorem}

\medskip

In particular, $p_c>0$ if and only if $\e(X_0^* m^{X_0^*})<\infty$. Assuming $\e(X_0^* m^{X_0^*})<\infty$, an equivalent and more suitable statement of Theorem \ref{t:CEGM} is as follows:
$$
\e_{p_c}(m^{X_0}) = (m-1) \e_{p_c} (X_0 m^{X_0})  \, ;
$$

\noindent accordingly, $p>p_c$ if and only if $\e_{p}(m^{X_0}) < (m-1) \e_{p} (X_0 m^{X_0})$, in which case we say that the system is supercritical, whereas $p<p_c$ means $\e_{p}(m^{X_0}) > (m-1) \e_{p} (X_0 m^{X_0})$, in which case we say that the system is subcritical.

It is known (\cite{bmxyz_questions}) that at criticality $p=p_c$, we have $\e_{p_c}(X_n) \to 0$ (when $n\to \infty$), a fortiori, $\p_{p_c} (X_n >0) \to 0$. The decay rate of $\p_{p_c} (X_n >0)$ was predicted for $m=2$ in Collet et al.~\cite{collet-eckmann-glaser-martin} (see their equation (AIII.10)) and in Derrida and Retaux~\cite{derrida-retaux}, and in \cite{bmxyz_questions} for general $m\ge 2$.

\medskip

\begin{conjecture}

 Assuming $\e [ (X_0^*)^3\, m^{X_0^*}] <\infty$, we would have
 \begin{equation}
     \p_{p_c} (X_n >0) \sim \frac{c_0}{n^2}, \qquad n\to \infty,
     \label{4/n2}
 \end{equation}

 \noindent where $c_0 = c_0(m) := \frac{4}{(m-1)^2}$, and $a_n \sim b_n$, $n\to \infty$, means $\lim_{n\to \infty} \frac{a_n}{b_n} =1$.

\end{conjecture}

\medskip

The conjecture remains open. It has been proved in \cite{xyz_sustainability} that if $\e(s_0^{X_0^*})<\infty$ for some $s_0>m$, then
\begin{equation}
    \p_{p_c} (X_n >0) = \frac{1}{n^{2+o(1)}}, \qquad n\to \infty,
    \label{xyz_sustainability}
\end{equation}

\noindent where $o(1)$ stands for an expression going to $0$ as $n\to \infty$.

Our main result removes the $o(1)$ expression on the right-hand side of \eqref{xyz_sustainability}, establishing that $\frac{1}{n^2}$ is indeed the order of magnitude of $\p_{p_c} (X_n >0)$ for large $n$, but we have not been able to prove the full conjecture:

\medskip

\begin{theorem}
\label{t:sustainability_finite}

 Assume $\e(s_0^{X_0^*})<\infty$ for some $s_0>m$. There exist constants $0<c_1 \le c_2 <\infty$  such that for all $n\ge 1$,
 \begin{equation}
     \frac{c_1}{n^2} \le \p_{p_c} (X_n >0) \le \frac{c_2}{n^2}.
     \label{main}
 \end{equation}

\end{theorem}

\medskip

We say a few words about the proof of Theorem \ref{t:sustainability_finite}, which is rather different from the proof of \eqref{xyz_sustainability} presented in \cite{xyz_sustainability}. A key ingredient is a {\it dynamical} version of the model, by means of a natural embedding of models of all parameters $p\in [0, \, 1]$, i.e., a family of models indexed by $p\in [0, \, 1]$ within a same probability space. This family was introduced in \cite{C2025}, in the proof of infinite derivability with respect to $p$ of the free energy $F_\infty(p)$ defined in \eqref{free_energy}, even though the idea of coupling models with two different values of $p$ had previously appeared in several places (\cite{bmvxyz_conjecture_DR}, \cite{xyz_sustainability}, \cite{xyz_dual}). By exploiting this dynamical presentation of the model, we are going to establish an exact formula for $\frac{\d}{\d p} \p (X_n >0)$:
$$
 \frac{\d}{\d p} \p (X_n \ge 1)
 =
 \sum_{k=0}^\infty \e (S_n^{(k,0)}) \, \p(X_0^*\ge k+1),
$$

\noindent and more generally, a formula  for $\frac{\d}{\d p} \p (X_n \le \ell )$ for integers $\ell \ge 0$:
$$
 \frac{\d}{\d p} \p (X_n \le \ell)
 =
 - \sum_{k=0}^\infty \e ( S_n^{(k,\ell)} ) \, \p ( X_0^*\ge k+1 ).
 \leqno\eqref{e:derX<=l}
$$

\noindent [The meaning of $S_n^{(k,0)}$ and $S_n^{(k,\ell)}$ is given in Section \ref{s:setting}.] Once  \eqref{e:derX<=l} is obtained, the main concern is to study the quantity $\e ( S_n^{(k,\ell)} )$ for $k\ge 0$ and $\ell \ge 0$, when the parameter $p$ lies in the neighbourhood of $p_c$.

Incidentally, the quantity $\e ( S_n^{(k,\ell)} )$
is not new in the literature: we introduced it in \cite{xyz_sustainability} in the proof of \eqref{xyz_sustainability}, even though it only played a marginal role in \cite{xyz_sustainability} because we were not able to describe its asymptotic behaviours, other than via the mean $\sum_{k=0}^\infty \mu_0(k) \e( S_n^{(k,\ell)})$ with an appropriate choice of the weights $\mu_0(k)$.

{F}rom \eqref{e:derX<=l}, we are going to obtain an upper bound (Proposition \ref{p:DeltaE}) for a weighted sum $\sum_{k=0}^\infty \nu_0(k, \, t) \E(S_n^{(k,\ell)})$ with a conveniently chosen coefficient array $\nu_0(k, \, t)$ (where $t$ is a parameter depending on $p$), which, in turn, will imply the following strengthened version of the upper bound in Theorem \ref{t:sustainability_finite}: under the assumptions of the theorem, there exists a constant $c_{5}>0$ such that for all integers $n\ge 0$ and $\ell\ge 1$,
$$
\P_{\! p_c}(X_n\ge \ell) \le \frac{c_{5}}{(n+\ell)^2} m^{-\ell}.
$$

\noindent The proof of the lower bound relies on a deeper analysis of $\e ( S_n^{(k,\ell)} )$: this time, we need to know about the quantity itself, instead of for a convenient weighted sum. Somehow curiously, it is an {\it upper} bound for $\e ( S_n^{(k,\ell)} )$ that will play a crucial role. We are going to prove in Lemma \ref{l:sum<un} the existence of a constant $c_{55}>0$ such that for $p\in (0, \, p_c]$ and integers $n\ge 1$, $k\ge 0$ and $\ell\ge 0$,
$$
\E(S_n^{(k, \ell)}) \le c_{55} \, (k+1) m^{k-\ell}\,\frac{n}{n+\ell}.
$$

\noindent This upper bound for $\E(S_n^{(k, \ell)})$ will yield, as we are going to see in Proposition \ref{p:lower}, the following {\it lower} bound for $\E(S_n^{(k, \ell)})$, somehow locally in $\ell$: for any given $\lambda>0$, there exist positive constants $c_{15}$, $c_{16}$, $c_{17}$ and positive integer $L\ge 1$ such that for any $n\ge c_{15}$, $p\in [p_c-\frac{c_{16}}{n^2}, \, p_c]$ and $0\le \ell\le \lambda n$,
$$
\max\limits_{0\le k< L} \E (S_n^{(k,\ell)}) \ge c_{17} \, m^{-\ell}.
$$

\noindent Once this is done, it will painlessly imply the following strengthened version of the lower bound in Theorem \ref{t:sustainability_finite}: under the assumptions of the theorem, for any $\lambda>0$, there exist positive constants $c_{18}$ and $c_{19}$ such that for $n\ge c_{18}$ and $0\le \ell \le \lambda n$,
$$
\P_{\! p_c}(X_n \ge \ell+1) \ge  \frac{c_{19}}{n^2} m^{-\ell}.
$$

\noindent Summarizing, we see that Theorem \ref{t:sustainability_finite} holds actually for $\P_{\! p_c}(X_n \ge \ell+1)$, uniformly in $\ell$ in the upper bound, and in a local sense in $\ell$ in the lower bound.

\subsection{Related literature}

The Derrida--Retaux model has a relatively rich literature. We refer to the seminal paper \cite{bz_DRsurvey} for a survey on the topic until 2020. While the same recursion formula \eqref{DR_def} appeared in a parking scheme, with a possibly random choice of $m$, there are far less results for the Derrida--Retaux model than for the parking model, due to an essential difference in the choice of the initial distribution: the randomness in the Derrida--Retaux model  exclusively originates from the initial generation, whereas additional random information is added at each generation in the parking model. For this reason, the parking model has been studied even with a random value of $m$, corresponding to a Galton--Watson genealogical tree instead of the rooted regular tree in the Derrida--Retaux model. The parking model, from its introduction by Lackner and Panholzer \cite{lackner-panholzer}, has witnessed many spectacular developments, especially thanks to its relation with random trees; see \cite{goldschmidt-przykucki}, \cite{aldous-contat-curien-henard}, \cite{contat-curien_25a}, \cite{contat-curien_25b} to name but a few.

In the study of the Derrida--Retaux model, however, one is bare-handed, except for the moment generating function as a computational tool. It is for this reason that many questions remain unanswered (mentioned in \cite{bz_DRsurvey}); for example, Theorem \ref{t:CEGM} breaks down if $m$ is random. Recent progress concerns more often the continuous-time Derrida--Retaux model which is a generalized version of the original Derrida--Retaux model, introduced in \cite{HMP}, where many corresponding critical problems were solved, such as the sustainability probability or the scaling limit; the scaling limit, which is believed to be also the scaling limit of the usual Derrida--Retaux model, turns out to be an interesting growth-fragmentation process in the sense of Bertoin~\cite{bertoin}. A special but particularly interesting case of the Derrida--Retaux model with a random $m$ was studied in \cite{AHM} and \cite{li-zhang_24b}; partly replying on the results in \cite{AHM} and \cite{li-zhang_24a}, a scaling limit in the sense of local convergence for this case was established in \cite{bai-zhang}. It is worth noting that when $m$ is fixed, which is the case in the present paper, no scaling limit has been rigorously proved yet. On the other hand, Li and Zhang~\cite{li-zhang_24a} studied the Markovian characters of the generalized Derrida--Retaux model, and computed the transition kernel and the infinitesimal generator.

We also mention that the scaling limit of the generalized Derrida--Retaux model was studied in \cite{DDS} as an exactly solvable example extending the validity of a general result by Bertoin and Watson~\cite{bertoin-watson} for growth-fragmentation processes, and in \cite{DS} for an exact connection with Aldous's Brownian CRT. One may wonder whether there would be a relation between this scaling limit and the Brownian growth-fragmentation process (\cite{bertoin-budd-curien-kortchemski}, \cite{bertoin-curien-kortchemski}, \cite{da_silva-powell-watson}, \cite{legall-riera}) that appeared in the scaling limit of parking trees (\cite{contat-curien_25a}).

The rest of the paper is as follows. In Section \ref{s:setting}, we present a natural and known hierarchical setting of the model. Theorem \ref{t:sustainability_finite} is proved in Section \ref{s:pf}, based on some technical estimates (Proposition \ref{p:DeltaE} for the upper bound in the theorem, Proposition \ref{p:lower} for the lower bound). Proposition \ref{p:DeltaE} is proved in Section \ref{s:DeltaE}, while Proposition \ref{p:lower} in Section \ref{s:lower}. In Section \ref{s:prelim}, some preliminary results are presented; they will be used in Sections \ref{s:DeltaE} and \ref{s:lower}.

Throughout this paper, some unimportant constants are denoted by $c_i$; they are independent of $(p, \, n)$.

\section{A hierarchical representation}
\label{s:setting}

Let $(X_n,\,n\ge 0)$ be a Derrida--Retaux system with $p=\P(X_0\ge 1)$. We embed it in a tree. Let $\mathbb{T}$ be a  (reversed) $m$-ary tree. For any vertex $v\in \mathbb T$, we let $|v|$ be its generation, the generation $|v|=0$ corresponding to the initial generation. We let $X(v)$, $v\in \mathbb T$ with $|v|=0$ be i.i.d. with the law of $X_0$. We then construct $X(v)$ for any $v\in \mathbb T$ by induction. For $v\in \mathbb T$ with $|v|\ge 1$, we denote by $v^{(1)},\ldots,v^{(m)}$ its $m$ parents at generation $|v|-1$ and define
\begin{equation}\label{def:Xv}
X(v)= (X(v^{(1)})+\ldots+X(v^{(m)})-1)^+.
\end{equation}
Then  $(X(v),\,|v|=n)$ are i.i.d. with law $X_n$. For $n\ge 0$, we let $\ee_n$ be the first lexicographic vertex in the $n$-th generation of $\mathbb T$ and denote by $\mathbb T_n$ the (reversed) subtree composed of $\ee_n$ and its ancestors in the first $n$ generations.

\bigskip

For $v\in \mathbb T$ a vertex at generation $j$ and $n\ge j$, we let  $v_n$ be the unique descendant of $v$ in generation $n$, and $\text{sibl}(v_n)$ be the set of siblings of $v_n$, i.e. the parents of $v_{n+1}$ different from $v_n$. We set
\[
\xi_n(v):=\sum_{y \, \in \,\text{sibl}(v_n)} X(y).
\]
In particular, we can rewrite \eqref{def:Xv} as $X(v_{n+1})=(\xi_n(v)+X(v_n)-1)^+$. Therefore, if we denote by $\xi_n$  a generic r.v. with law $\xi_n(v)$, we have
\begin{equation}\label{e:recur_xi}
\xi_n   {\buildrel \mathrm{law} \over =} X_{n,1}+\ldots+X_{n,m-1},\qquad    X_{n+1} {\buildrel \mathrm{law} \over =} (X_n+\xi_n-1)^+
\end{equation}
where $\xi_n$ and $X_n$ are taken independent.

The notion of pivotal vertices, taken from \cite[Definition 2.1]{xyz_sustainability}, will play a crucial role in the proof. Recall from \cite[Section 2]{xyz_sustainability} that a path $(v=v_0,v_1,\ldots,v_n)$ is called {\it open} if
\[
X(v)+\xi_0(v)+\ldots+\xi_i(v)\ge i+1, \qquad \forall 0\le i\le n-1.
\]
In other words, $X(v_{i+1})=\xi_i(v)+X(v_i)-1$, $0\le i\le n-1$.

\begin{definition}\label{d:pivot}
Let $v$ be a vertex with $|v|=0$. For $k,n\ge 0$ and $\ell\ge 0$, we say that $v$ is a $(k,\ell)_n$-pivotal vertex if $k+\xi_0(v)+\xi_1(v)+\ldots+\xi_{n-1}(v)=n+\ell$ and
\[
k+\xi_0(v)+\xi_1(v)+\ldots + \xi_i(v) \ge i+1,\qquad \forall\, 0\le i\le n-1.
\]
We let $S_n^{(k,\ell)}$ be the number of $(k,\ell)_n$-pivotal vertices in $\mathbb T_n$ at generation $0$.
\end{definition}
In other words, a vertex at generation $0$ is a $(k,\ell)_n$-pivotal vertex if, were the value of $X(v)$ be $k$, its path up to $v_n$ would be open and the value $X(v_n)$ would be $\ell$.  More generally, for $0\le j\le n$, we say that a vertex $v$ with $|v|=j$ is $(k,\ell)_{j,n}$-pivotal if it is $(k,\ell)_{n-j}$-pivotal in the sense of Definition \ref{d:pivot} for the system starting at generation $j$. In other words, $k+\xi_j(v)+\xi_{j+1}(v)+\ldots+\xi_{n-1}(v)=n-j+\ell$ and
\[
k+\xi_j(v)+\xi_{j+1}(v)+\ldots+\xi_i(v) \ge i-j+1,\qquad \forall\, j\le i\le n-1.
\]
Naturally, we let $S_{j,n}^{(k,\ell)}$ denote the number of $(k,\ell)_{j,n}$-pivotal vertices. We will repeatedly use the following equality, see \cite[Equation (5.7)]{xyz_sustainability}. For any $0\le M\le n$ and $k,\ell\ge 0$,
\begin{equation}\label{e:5.7}
\E(S_n^{(k,\ell)}) = \sum_{h=0}^{n-M+\ell}\E(S_M^{(k,h)})\E(S_{M,n}^{(h,\ell)}).
\end{equation}
We also observe that
\begin{equation}\label{e:S0_S1}
S_{n,n}^{(k,\ell)}={\bf 1}_{\{k=\ell\}}, \qquad S_{n,n+1}^{(k,\ell)}=\sum_{v\in \mathbb T_{n+1},\,|v|=n} {\bf 1}_{\{\xi_n(v)=\ell-k+1\}} .
\end{equation}

 Finally, for $s>0$ such that $\mathbb E[s^{X_0}]<\infty$, we define $G_n(s):= \mathbb E[s^{X_n}]$. The recurrence equation \eqref{DR_def} implies that 
\begin{equation}\label{e:Gn}
sG_{n+1}(s) = G_n(s)^m+(s-1)G_n(0)^m.
\end{equation}

\section{Proof of Theorem \ref{t:sustainability_finite}}
\label{s:pf}

The next lemma will help us control the sustainability probability via the mean number of pivotal vertices.

\begin{lemma}\label{l:dP(X_n>0)}Let $p\in (0,1)$, then for any $n\ge 0$ and $\ell\ge 0$,
\begin{align}\label{e:derX<=l}
 \frac{\d}{\d p} \P(X_n\le  \ell)=  -  \sum_{k=0}^\infty \E(S_n^{(k,\ell)})\P(X_0^*\ge k+1).
\end{align}
\end{lemma}

\proof  Fix $p \in (0,1)$. We will prove \eqref{e:derX<=l} by induction on $n$. Consider  the case $n=0$ and take $\ell\ge 0$. Since $P_{X_0}=(1-p)\delta_0+pP_{X_0^*}$, we have
\begin{align*}
\frac{\d}{\d p} \P(X_0\le  \ell)=-\frac{\d}{\d p} \P(X_0\ge  \ell+1)=-\frac{\d}{\d p}\big(p\P(X_0^*\ge \ell+1)\big)=-\P(X_0^*\ge \ell+1).
\end{align*}
 Since $S_0^{(k,\ell)}={\bf 1}_{\{k=\ell\}}$, we obtain  $\sum\limits_{k=0}^\infty \E(S_n^{(k,\ell)})\P(X_0^*\ge k+1)=\P(X_0^*\ge \ell+1)$. Hence \eqref{e:derX<=l} holds for $n=0$ and all $\ell\ge 0$.

 Next we assume that \eqref{e:derX<=l} holds for $n$ and  prove it still holds for $n+1$. Since $X_{n,1}, \cdots, X_{n,m}$ have the same law as $X_n$, and in view of \eqref{e:recur_xi},
 \begin{align*}
 \frac{\d}{\d p}\P(X_{n+1}\le \ell)=&\frac{\d}{\d p}\P(X_{n,1}+X_{n,2}+\cdots+X_{n,m}\le \ell+1)\\
 =&\sum_{i=1}^m \sum_{h=0}^{\ell+1} \P\left(\sum_{j\in \{1,2,\cdots,m\}\backslash\{i\}} X_{n,j}=\ell+1-h\right)   \frac{\d}{\d p}\P(X_{n,i}\le  h)  \\
 =& m  \sum_{h=0}^{\ell+1} \P(\xi_n=\ell+1-h)   \frac{\d}{\d p}\P(X_n\le  h) .
 \end{align*}
By the induction hypothesis,  \eqref{e:derX<=l} holds for $n$, i.e., $\frac{\d}{\d p}\P(X_n\le  h)=- \sum_{k=0}^\infty \E(S_n^{(k,h)})\P(X_0^*\ge k+1)$ for all $h$. Therefore
\begin{align*}
\frac{\d}{\d p}\P(X_{n+1}\le \ell)= - m  \sum_{h=0}^{\ell+1} \P(\xi_n=\ell+1-h)  \sum_{k=0}^\infty \E(S_n^{(k,h)})\P(X_0^*\ge k+1)\\
=-m  \sum_{k=0}^\infty \P(X_0^*\ge k+1) \left( \sum_{h=0}^{\ell+1} \P(\xi_n=\ell+1-h)  \E(S_n^{(k,h)})\right)
\end{align*}
By  \eqref{e:5.7} and \eqref{e:S0_S1}, we have $\E(S_{n+1}^{(k,\ell)})=\sum\limits_{h=0}^{\ell+1}\E(S_n^{(k,h)})\E(S_{n,n+1}^{(h,\ell)})= m\sum\limits_{h=0}^{\ell+1}\E(S_n^{(k,h)})\P( \xi_n=\ell+1-h)$. Hence
$$
\frac{\d}{\d p}\P(X_{n+1}\le \ell)= - \sum_{k=0}^\infty \P(X_0^*\ge k+1) \E(S_{n+1}^{(k,\ell)}),
$$
and so \eqref{e:derX<=l} holds for $n+1$. The proof of the lemma is complete. \qed \\

\subsection{Upper bound of Theorem \ref{t:sustainability_finite}}

Assume that $\E(s_0^{X_0^*})<\infty$ for some $s_0>m$ henceforth. For any $n,k\in \{0,1,2,\cdots\}$, $s\in [m,s_0)$, set
\begin{equation}\label{e:nu_def}\nu_n(k,s) := ~s^{-k}\E(\, [ (m-1)X_n-1 ] \, s^{X_n} {\bf 1}_{\{X_n\ge k+1\}}\,).
   \end{equation}
   We also define
   $$\mu_n(k):=m^{-k}\E([1-(m-1)X_n]m^{X_n} {\bf 1}_{\{X_n\le k\}}).$$
   Recall that for $p\in (0,p_c]$ and $n\ge 0$,
   \begin{equation}\label{e:positive}
   \E([1-(m-1)X_n]m^{X_n}) \ge 0
   \end{equation}
   with equality if and only if $p=p_c$, see \cite{collet-eckmann-glaser-martin}. In particular, when $p=p_c$, $\nu_n(k,m)=\mu_n(k)$.

\begin{fact}\label{fact:pivotal} (\cite[Theorem 2.2]{xyz_sustainability}) For $n\ge 0$ and $\ell\ge 0$,
$$
\sum_{k=0}^\infty \mu_0(k) \E(S_n^{(k,\ell)})=\mu_n(\ell).
$$
\end{fact}

The importance of Fact \ref{fact:pivotal} was demonstrated in  \cite{xyz_sustainability}. The next proposition will be proved in Section \ref{s:DeltaE}.

\begin{proposition}\label{p:DeltaE}  Let $p\in (0, p_c)$ and  set $\varepsilon:=p_c-p$.  There exist constants $\alpha>0$, $c_{3}>0, c_{4}>0$ and $  \varepsilon_0>0$ such that if $\varepsilon<\varepsilon_0$ then
  for any    $n\ge \lfloor 2 \varepsilon^{-1/2}\rfloor$ and $\ell\ge 0$,
\begin{equation}\label{e:exp_nu_S}
\sum_{k=0}^\infty \nu_0(k,t) \E(S_n^{(k,\ell)})\le c_{3}  \ee^{-c_{4} \varepsilon^{1/2} n}t^{-\ell}
\end{equation}
where $t:=m+\alpha \varepsilon^{1/2}$.
\end{proposition}

We can then deduce the upper bound of Theorem \ref{t:sustainability_finite}, which is a consequence of the following theorem.

\begin{theorem}\label{t:sus_upper_bound} There exists a constant   $c_{5}>0$  such that for any   $\ell\ge 1$ and  $n\ge 1$,
$$
\P_{p_c}(X_n\ge \ell)\le \frac{c_{5}}{(n+\ell)^2} m^{-\ell}.
$$

\end{theorem}

\proof From   \cite[proof of Proposition 2.1, page 7, line -4]{xyz_dual} there exist    some constants $c_i>0, ~6\le i\le 9$ which satisfy for all $n\ge M$ and $p=p_c-\varepsilon \in (0,p_c)$
\begin{equation}\label{e:2.19}
 \E(s_*^{X_n})\le 1+(s_*-m)\ee^{-(n-M)c_{6}\varepsilon^{1/2}},
\end{equation}
where  $M \ge 1$ is an integer in  $[c_{7}\varepsilon^{-1/2}, c_{8}\varepsilon^{-1/2}] $ (according to  \cite[Lemma 2.6]{xyz_dual}) and $s_*=m+\frac{c_{9}}{M}$.  So, for any $n\ge 2c_{8} \varepsilon^{-1/2}$ and $s\in [m, m+\frac{c_{9}}{c_{8}}\varepsilon^{1/2}]$,
\begin{equation}\label{e:s>m_expdecay}
G_n(s)=\E(s^{X_n})\le \E(s_*^{X_n})\le 1+ c_{9} c_{7}^{-1}\varepsilon^{1/2} \ee^{- \frac{1}{2}c_{6}\varepsilon^{1/2} n}.
\end{equation}
 Let us consider the case $\ell=1$ first. Recall from \eqref{l:dP(X_n>0)} that for any $p\in (0,1)$ and $n\ge 0$,  we have
$$
\frac{\d}{\d p}\P(X_n\ge 1)=\sum_{k=0}^\infty \E(S_n^{(k,0)})\P(X_0^*\ge k+1).
$$
Let  $\varepsilon_0\in (0,1)$ be as in   Proposition \ref{p:DeltaE}  and  write $c_{10}:=\lfloor    2\varepsilon_0^{-1/2} + 2c_{8} \varepsilon_0^{-1/2}  \rfloor+1+ 4 p_c^{-1/2}$. Fix $n\ge c_{10}$.
   We will calculate $\frac{\d}{\d p}\P(X_n\ge 1)$  separately in  two situations: $p\in (p_c-4 n^{-2}, p_c)$ and $p\in (p_c-\varepsilon_0, p_c-4 n^{-2})$.

  We treat the first case. Let $p\in (p_c-4 n^{-2}, p_c)$.  Then $p\ge p_c-4 n^{-2}\ge \frac{p_c}{2}$ since $n\ge 4 p_c^{-1/2}$. Using \eqref{e:positive} for the first inequality, we get that for any $k\ge 1$,
 \begin{align*}
 m^k\mu_0(k)=& ~\E([1-(m-1)X_0]m^{X_0}{\bf 1}_{\{X_0\le k\}})\\
 \ge & ~\E ([(m-1)X_0-1]m^{X_0}{\bf 1}_{\{X_0\ge k+1\}})\\
 = & ~p\E ([(m-1)X_0^*-1]m^{X_0^*}{\bf 1}_{\{X_0^*\ge k+1\}})\\
 \ge& ~ \frac{p_c}{2}  m^k \P(X_0^*\ge k+1).
 \end{align*}
 Let $c_{11}=\max(\frac{2}{p_c},\frac{1}{1-p_c})$. Note that $\mu_0(0)=1-p\ge 1-p_c$. Then $c_{11}\ge \sup_{k\ge 0}\{ \frac{\P(X_0^*\ge k+1)}{  \mu_0(k)}\}$  and

 $$
 \frac{\d}{\d p}\P(X_n\ge 1)\le c_{11}\sum_{k=0}^\infty   \mu_0(k)\E(S_n^{(k,0)}).
 $$
  Since   $\sum_{k=0}^\infty \mu_0(k) \E(S_n^{(k,0)})=\mu_n(0)$ by Fact \ref{fact:pivotal} and $\mu_n(0)\le 1$ from its definition, we  find that $ \frac{\d}{\d p}\P(X_n\ge 1) \le c_{11}$.  It follows immediately that
\begin{align*}
\P_{p_c}(X_n\ge 1)-\P_{p_c-4 n^{-2}}(X_n\ge 1)\le&  \int_{p_c- 4  n^{-2}}^{ p_c} c_{11} ~   {\rm d} \, p \le  4 c_{11}     n^{-2}.
\end{align*}

We turn to the second case $p\in (p_c-\varepsilon_0,p_c- 4 n^{-2})$ and set $\varepsilon:=p_c-p$. Then $n\ge 2\varepsilon^{-1/2}$ and $0<\varepsilon <\varepsilon_0$.
 Let $\alpha$ and $t:=m+\alpha \varepsilon^{1/2}$  be as in Proposition   \ref{p:DeltaE}.
 This  proposition implies that
\begin{equation}\label{e:exdecresing}
\sum_{k=0}^\infty \nu_0(k,t) \E(S_n^{(k,0)})\le  c_{3}  \ee^{-c_{4} \varepsilon^{1/2} n}.
\end{equation}
  Clearly, $\nu_0(k,t)\ge \P(X_0\ge k+1)=p\P(X_0^*\ge k+1) $ for any $k\ge 1$, while $\nu_0(0,t)=\E([(m-1)X_0-1]t^{X_0}{\bf 1}_{\{X_0\ge 1\}})\ge \P(X_0\ge 2)=p\P(X_0^*\ge 2)  $. Since $p\ge p_c-\varepsilon_0>0$ and $\P(X_0^*\ge 2)>0  $,   we get
  $ \sup_{k\ge 0}\{ \frac{\P(X_0^*\ge k+1)}{  \nu_0(k,t)}\}\le    \frac{\P(X_0^*\ge 1)}{(p_c-\varepsilon_0)\P(X_0^*\ge 2)} =: c_{12}\in (0,\infty)$. Hence  in this case
$$
\frac{\d}{\d p}\P(X_n\ge 1)\le c_{12}\sum_{k=0}^\infty \nu_0(k,t) \E(S_n^{(k,0)})\le  c_{12}c_{3}  \ee^{-c_{4} (p_c-p)^{1/2} n}.
$$
We deduce that
\begin{align*}
\P_{p_c- 4 n^{-2}}(X_n\ge 1)- \P_{p_c-\varepsilon_0}(X_n\ge 1) \le & ~ \int_{p_c-\varepsilon_0}^{ p_c- 4 n^{-2}}  c_{12}c_{3}  \ee^{-c_{4} (p_c-p)^{1/2} n}~  {\rm d} \, p\\
\le& ~  c_{12}c_{3} \int_0^\infty \ee^{-t} \frac{2t}{c_{4}^2 n^2} {\rm d} \, t\\
=&  ~ \frac{2 c_{12}c_{3}}{c_{4}^2  n^2}.
\end{align*}
By \eqref{e:s>m_expdecay},   $\E_{p_c-\varepsilon_0}(m^{X_n})\le  1+ c_{9} c_{7}^{-1}\varepsilon_0^{1/2} \ee^{- \frac{1}{2}c_{6}\varepsilon_0^{1/2} n}$ since $n\ge 2c_{8} \varepsilon_0^{-1/2}$. Hence
$$\P_{p_c-\varepsilon_0}(X_n\ge 1)\le  \E_{p_c-\varepsilon_0}(m^{X_n})- 1\le  c_{9} c_{7}^{-1}\varepsilon_0^{1/2} \ee^{- \frac{1}{2}c_{6}\varepsilon_0^{1/2} n}.$$
Combining the above inequalities, we get for any  $n\ge c_{10}$,
\begin{align*}
\P_{p_c}(X_n\ge 1)=&  \P_{p_c-\varepsilon_0}(X_n\ge 1)+ [ \P_{p_c-4n^{-2}}(X_n\ge 1)-  \P_{p_c-\varepsilon_0}(X_n\ge 1) ]\\
  &~~~~~~~~~~~~~~+  [  \P_{p_c}(X_n\ge 1)-\P_{p_c-4n^{-2}}(X_n\ge 1)   ]\\
\le& c_{9} c_{7}^{-1}\varepsilon_0^{1/2} \ee^{- \frac{1}{2}c_{6}\varepsilon_0^{1/2} n} +\frac{2 c_{12}c_{3}}{c_{4}^2  n^2} + 4 c_{11}    n^{-2} .
\end{align*}
Writing  $c_{13}:=\max\{c_{10}^2, \frac{2 c_{12}c_{3}}{c_{4}^2  }+4 c_{11} + c_{9} c_{7}^{-1}\varepsilon_0^{1/2} \cdot \max\limits_{x\ge 1}   x^2 \ee^{- \frac{1}{2}c_{6}\varepsilon_0^{1/2} x}$\}, we get
\begin{equation}\label{e:PX>1_uppper}
\P_{p_c}(X_n\ge 1)\le \frac{c_{13}}{n^2}, \quad n\ge 1.
\end{equation}

Next, consider  $\ell\ge 2$. We observe that
\[
\bigcup_{v\in \mathbb T_{n+\ell-1},|v|=n}\{X(v) \ge  \ell\}\cap \{\xi_n(v)=\ldots=\xi_{n+\ell-2}(v)=0\}\subset \{X(\ee_{n+\ell-1})\ge 1\}.
\]
The left-hand side is a disjoint union. Moreover, by independence,
\begin{align*}
\P_{p_c}(X(v) \ge  \ell, \xi_n(v)=\ldots=\xi_{n+\ell-2}(v)=0)& = \P_{p_c}(X(v)\ge \ell)\prod_{i=n}^{n+\ell- 2}\P_{p_c}(\xi_i(v)=0)   \\
&= \P_{p_c}(X_n\ge \ell)\prod_{i=n}^{n+\ell- 2}\P_{p_c}(\xi_i=0).
\end{align*}
We deduce that $\P_{p_c}(X_n\ge \ell)\le \frac{\P_{p_c}(X_{n+\ell-1}\ge 1)}{m^{\ell-1} \prod_{i=n}^{n+\ell-2}\P_{p_c}(\xi_i=0) }$.  We note that $\P_{p_c}(\xi_i\ge 1)\le m \P_{p_c}(X_i\le 1)\le \frac{mc_{13}}{i^2}$, $i\ge 1$,  hence $c_{14}:= \frac{1}{\prod_{i=0}^{\infty}\P_{p_c}(\xi_i=0)} \in (0,\infty)$.
It follows from \eqref{e:PX>1_uppper} that for any $n\ge 1$,
$$
\P_{p_c}(X_n\ge \ell)\le   \frac{m c_{13} c_{14}  }{(n+\ell-1)^2} m^{-\ell}.
$$
Taking $c_{5}:=4m c_{13} c_{14}$ completes the proof of the   theorem.\qed\\

\subsection{Lower bound of Theorem \ref{t:sustainability_finite}}

The next proposition will be proved in Section \ref{s:lower}.

\begin{proposition} \label{p:lower} Fix $\lambda>0$ a constant. There exist constants $c_{15},c_{16},c_{17}>0$ and $L\ge 1$ such that $\P(X_0^*=L)>0$ and for any $n\ge c_{15}$,   $p\in   [p_c-\frac{c_{16}}{n^2}, p_c]$ and $0\le \ell\le \lambda n$,
\begin{equation}\label{Z:firstmoment}
\max\limits_{  0\le k< L }\E(S_n^{(k,\ell)}) \ge  c_{17}m^{-\ell}.
\end{equation}
\end{proposition}

The lower bound of Theorem \ref{t:sustainability_finite} is then a direct consequence of the following result.
\begin{theorem} \label{p:lowerbound}    Fix $\lambda>0$ a constant.  There exist   constants $c_{18},c_{19}>0$ such that for all $n\ge c_{18}$ and $0\le \ell\le \lambda n$,
 $$\P_{p_c}(X_n \ge \ell+1) \ge  \frac{c_{19}}{n^2} m^{-\ell}.$$ \end{theorem}

\proof Fix $n\ge c_{15}$  and $0\le \ell\le \lambda n$.   By Lemma \ref{l:dP(X_n>0)}, we obtain
\begin{align}
  \nonumber ~\frac{\d}{\d p} \P(X_n\ge  \ell+1)= &  \sum_{k=0}^\infty \E(S_n^{(k,\ell)})\P(X_0^*\ge k+1)  \\
\label{e:key_low_der}  \ge & \max\limits_{0\le k< L}\E(S_n^{(k,\ell)})\P(X_0^*=L).
\end{align}

Then by \eqref{Z:firstmoment} and \eqref{e:key_low_der}, writing $c_{20}:=c_{17}\P(X_0^*=L)\in (0,\infty)$, we have for any  $p\in   [p_c-\frac{c_{16}}{n^2}, p_c]$,
$$
\frac{\mathrm{d}}{\mathrm{d} p} \, \P_{\! p} (X_n \ge \ell+1) \ge  c_{20} m^{-\ell}.
$$
It follows that
$$
\P_{p_c}(X_n\ge \ell+1)\ge \P_{p_c-\frac{c_{16}}{n^2}}(X_n\ge \ell+1)+  c_{20} m^{-\ell} \cdot \frac{c_{16}}{n^2}\ge \frac{c_{16}c_{20}}{n^2}m^{-\ell}.
$$
Taking $c_{19}:=c_{16}c_{20}$ completes   the proof of the theorem.
\qed

\section{Preliminary estimates}
\label{s:prelim}

\subsection{  Properties of pivotal vertices}\label{sub:ES}

Recall the definition of $S_{j,n}^{(k,\ell)}$ in Section \ref{s:setting}. The following result will help our computations.
Note that  the summations on both sides of  \eqref{p:pivotal0000} are indeed finite sums since that
$S_{j,n}^{(k,\ell)}=0$ for any $k>n-j+\ell$.

\begin{theorem}\label{l:gen_S_h_n} Let  $\{a_{j,\ell}\}_{j,\ell\ge 0}$ and $\{b_{j,\ell}\}_{j,\ell\ge 0}$ be two collections of real numbers and  assume that for all $j,\ell\ge 0$,
\[
 \sum_{k=0}^{\ell+1} ~a_{j,k} \P(\xi_j=\ell+1-k)=\frac{1}{m}(a_{j+1,\ell}+b_{j,\ell}).
 \]
 Then  for any $n\ge j\ge 0$ and $\ell\ge 0$,
\begin{equation}\label{p:pivotal0000}
 \sum_{k=0}^\infty a_{j,k} \E(S_{j,n}^{(k,\ell)})=  a_{n,\ell} +\sum_{h=j}^{n-1}  \, \sum_{k=0}^\infty \,   \, b_{h,k}  \, \E( S_{h+1,n}^{(k,\ell)}  )
\end{equation}
with the convention $\sum_{\emptyset}:=0$.
\end{theorem}

\proof    We prove \eqref{p:pivotal0000} by induction over $j$, from $n$ to $0$. The equality holds for $j=n$ since  $S_{n,n}^{(k,\ell)}={\bf 1}_{\{k=\ell\}}$ for all $k,\ell\ge 0$, which implies $\sum_{k=0}^{\infty}   a_{n,k} \E(S_{n,n}^{(k,\ell)})=a_{n,\ell}$. Suppose it holds for $j+1\le n$ and let us prove it for $j$. By the induction hypothesis,
\[
 \sum_{k=0}^\infty a_{j+1,k} \E(S_{j,n}^{(k,\ell)})=a_{n,\ell} +\sum_{h=j+1}^{n-1}  \, \sum_{k=0}^\infty \,   \, b_{h,k}  \, \E( S_{h+1,n}^{(k,\ell)}  ).
\]
Therefore we need to prove that
\begin{align}\label{e:DS_j+1_j}
 \sum_{k=0}^\infty a_{j,k} \E(S_{j,n}^{(k,\ell)}) =& \sum_{k=0}^{\infty}   a_{j+1,k} \E(S_{j+1,n}^{(k,\ell)}) + \sum_{k=0}^{\infty}  b_{j,k}   \E(S_{j+1,n}^{(k,\ell)}) .
\end{align}
By \eqref{e:5.7},
\[
\E(S_{j,n}^{(k,\ell)})=\sum_{u=0}^{\infty} \E(S_{j,j+1}^{(k,u)}) \E(S_{j+1,n}^{(u,\ell)}).
\]
 The Fubini theorem then entails that
\begin{align}
 \nonumber\sum_{k=0}^\infty a_{j,k} \E(S_{j,n}^{(k,\ell)})=&  \sum_{k=0}^\infty a_{j,k} \sum_{u=0}^{\infty} \E(S_{j,j+1}^{(k,u)}) \E(S_{j+1,n}^{(u,\ell)})\\
\label{e:j_h} =& \sum_{u=0}^{\infty} \E(S_{j+1,n}^{(u,\ell)}) \left(   \sum_{k=0}^\infty a_{j,k}   \E(S_{j,j+1}^{(k,u)}) \right).
\end{align}
By \eqref{e:S0_S1}, we have  $\E(S_{j,j+1}^{(k,u)})=m\P(\xi_{j}=u+1-k){\bf 1}_{\{k\le u+1\}}$.
  Thus
$$\sum_{k=0}^\infty a_{j,k}   \E(S_{j,j+1}^{(k,u)}) =   m \sum_{k=0}^{u+1} a_{j,k} \P(\xi_{j}=u+1-k). $$
By the assumption that  $\sum_{k=0}^{u+1} ~a_{j,k}~ \P(\xi_j=u+1-k)=\frac{1}{m}( a_{j+1,u}+b_{j,u})$, we further get
$$
\sum_{k=0}^\infty a_{j,k}   \E(S_{j,j+1}^{(k,u)}) = a_{j+1,u}+b_{j,u}.
$$
Therefore, combining   the above equation with \eqref{e:j_h}, we arrive at
\begin{align*}
 \sum_{k=0}^\infty a_{j,k} \E(S_{j,n}^{(k,\ell)})
 =& \sum_{u=0}^{\infty} \E(S_{j+1,n}^{(u,\ell)}) \left(  a_{j+1,u}+b_{j,u}       \right)\\
 =& \sum_{u=0}^{\infty}   a_{j+1,u} \E(S_{j+1,n}^{(u,\ell)}) +    \sum_{u=0}^{\infty}    b_{j,u}   \E(S_{j+1,n}^{(u,\ell)}) .
\end{align*}
It completes the proof of \eqref{e:DS_j+1_j}, which implies the theorem. \qed\\

For any $n,k\in \{0,1,2,\cdots\}$, $s\in [m,s_0)$,   set
\begin{equation}
  \label{e:delta_n}
\delta_n(s):= ~\E([1-(m-1)X_n]s^{X_n}).
   \end{equation}
Recall the notation $G_n$ in Section \ref{s:setting}.   The recurrence equation implies, see \cite[Equation (10)]{bmxyz_questions},
   \begin{equation}\label{e:recurr_delta}
   \delta_n(m)=\delta_0(m)\prod_{i=0}^{n-1}G_i(m)^{m-1},\, n\ge 1.
   \end{equation}

With the help of  Theorem \ref{l:gen_S_h_n}, we  obtain  the following two corollaries. Corollary \ref{p:pivotal00} will be useful  for  the proof of the Proposition \ref{p:lower}, while Corollary \ref{l:sum_s^{-k}_S_n_k} for both  Propositions \ref{p:lower} and \ref{p:DeltaE}.

\begin{corollary}\label{p:pivotal00} Fix $n\ge 0$ and $s\in [m,s_0)$. Then for each   $\ell\ge 0$, we have
$$
 \sum_{k=0}^\infty \nu_0(k,s) \E(S_{n}^{(k,\ell)})=  \nu_n(\ell,s)  +\sum_{h=0}^{n-1}  \, \sum_{k=0}^\infty \,   \, \delta_h(s) ms^{-k-1}\E(s^{\xi_h}{\bf 1}_{\{\xi_h\ge k+2\}})\, \E( S_{h+1,n}^{(k,\ell)}  ).
$$
\end{corollary}

\proof  Fix $s\in [m, s_0)$.  For $j\ge 0$ and $\ell\ge 0$,
\begin{align*}
 &    \sum_{k=0}^{\ell+1} \nu_{j}(k,s) \P(\xi_{j}=\ell+1-k)\\
=&  \sum_{k=0}^{\ell+1} s^{-k}\E(\, [(m-1)X_{j}-1 ] \, s^{X_{j}} {\bf 1}_{\{X_{j}\ge k+1\}} )\P(\xi_{j}=\ell+1-k)\\
=&   s^{-\ell-1}  \E(  [(m-1)X_{j}-1 ]  \, s^{X_{j}+\xi_{j}} {\bf 1}_{\{X_{j}+\xi_{j}\ge \ell+2, \xi_j\le \ell+1 \}}\,) \\
=&   s^{-\ell-1}  \E(  [(m-1)X_{j}-1 ]  \, s^{X_{j}+\xi_{j}} {\bf 1}_{\{X_{j}+\xi_{j}\ge \ell+2 \}}\,) +   s^{-\ell-1}  \E(  [1-(m-1)X_{j} ]  \, s^{X_{j}+\xi_{j}} {\bf 1}_{\{ \xi_{j}\ge \ell+2 \}}\,)\\
=&  s^{-\ell-1}  \E(  [(m-1)X_{j}-1 ]  \, s^{X_{j}+\xi_{j}} {\bf 1}_{\{X_{j}+\xi_{j}\ge \ell+2 \}}\,) + \delta_j(s) s^{-\ell-1}    \E(    s^{ \xi_{j}} {\bf 1}_{\{ \xi_{j}\ge \ell+2 \}}\,).
\end{align*}
On the other hand, on the event $\{X_j+\xi_j\ge 1\}$, $X_j+\xi_j {\buildrel \mathrm{law} \over =} X_{j+1}+1$ by \eqref{e:recur_xi}. Therefore
\[
\E(  [(m-1)X_{j}-1 ]  \, s^{X_{j}+\xi_{j}} {\bf 1}_{\{X_{j}+\xi_{j}\ge \ell+2 \}}\,) = \E(  [(m-1)X_{j}-1 ]  \, s^{X_{j+1}+1} {\bf 1}_{\{X_{j+1}\ge \ell+1 \}}\,).
\]
By symmetry, using the representation $X_{j+1}=(X_{j,1}+\ldots+X_{j,m}-1)^+$, for any $1\le i\le m$,
\begin{align*}
\E(  [(m-1)X_{j}-1 ]  \, s^{X_{j+1}+1} {\bf 1}_{\{X_{j+1}\ge \ell+1 \}}\,) &= \E(  [(m-1)X_{j,i}-1 ]  \, s^{X_{j+1}+1} {\bf 1}_{\{X_{j+1}\ge \ell+1 \}}\,)\\
& = \frac{1}{m}\E(  [(m-1)\sum_{i=1}^m X_{j,i}-m ]  \, s^{X_{j+1}+1} {\bf 1}_{\{X_{j+1}\ge \ell+1 \}}\,)
\\
& = \frac{1}{m}\E(  [(m-1)X_{j+1}-1 ]  \, s^{X_{j+1}+1} {\bf 1}_{\{X_{j+1}\ge \ell+1 \}}\,)\\
&=
\frac{1}{m}s^{\ell+1}\nu_{j+1}(\ell,s)
.
\end{align*}
Hence
\[
 \sum_{k=0}^{\ell+1} \nu_{j}(k,s) \P(\xi_{j}=\ell+1-k) = \frac{1}{m}  \nu_{j+1}(\ell,s)+ \delta_j(s) s^{-\ell-1}    \E(    s^{ \xi_{j}} {\bf 1}_{\{ \xi_{j}\ge \ell+2 \}}\,).
\]
The corollary is then a consequence of Theorem \ref{l:gen_S_h_n} with
\[
a_{j,k}=\nu_j(k,s),  \qquad b_{j,k}=m\delta_j(s) s^{-k-1}    \E(    s^{ \xi_{j}} {\bf 1}_{\{ \xi_{j}\ge k+2 \}}\,),
\]
 taking $j=0$ in \eqref{p:pivotal0000}.
\qed\\

\begin{corollary}\label{l:sum_s^{-k}_S_n_k} Let $s>0$ such that $\E(s^{X_0^*})<\infty$. Then for all $n \ge j\ge 0$,
 \begin{equation}\label{e:sum S_nkl}
\sum_{k=0}^\infty s^{-k}\E(S_{j, n}^{(k,\ell)})\le (\frac{m}{s})^{n-j} s^{-\ell} \prod_{i=j}^{n-1} G_i(s)^{m-1},\quad \ell\ge 0,
\end{equation} with the convention $\prod_\emptyset:=1$.
\end{corollary}
\proof Fix $s>0$ with $\E(s^{X_0^*})<\infty$. For each $j\ge 0$ and $k\ge 0$, set
$$a_{j,k}:= s^{-k} (\frac{m}{s})^j  \prod_{i=0}^{j-1} G_i(s)^{m-1}.$$
Then $\frac{m a_{j,k}}{a_{j+1,\ell}}=\frac{s^{\ell+1-k} }{  G_j(s)^{m-1}} $ for any $j\ge 0$, $k\ge 0$ and $\ell\ge 0$.
Noting also that  $\sum_{k=0}^{\ell+1}    \P(\xi_j=\ell+1-k)  s^{\ell+1-k}\le   \E(s^{\xi_j})=\E(s^{\sum_{i=1}^{m-1} X_{j,i}})=G_j(s)^{m-1}$   for any $j\ge 0$ and $\ell\ge 0$ by \eqref{e:recur_xi},  we get
\begin{align*}
b_{j,\ell}:=& ~ m\sum_{k=0}^{\ell+1}\P(\xi_j=\ell+1-k)a_{j,k} - a_{j+1,\ell}\\
= &~   \frac{a_{j+1,\ell}}{G_j(s)^{m-1}} \sum_{k=0}^{\ell+1}\P(\xi_j=\ell+1-k) s^{\ell+1-k}   -  a_{j+1,\ell}\le   0.
\end{align*}
Applying Theorem \ref{l:gen_S_h_n}, we get
$$
 \sum_{k=0}^\infty a_{j,k} \E(S_{j,n}^{(k,\ell)})=  a_{n,\ell} +\sum_{h=j}^{n-1}  \, \sum_{k=0}^\infty \,   \, b_{h,k}  \, \E( S_{h+1,n}^{(k,\ell)}  )\le a_{n,\ell}.
$$
Equation \eqref{e:sum S_nkl} follows.
\qed\\

\subsection{Some estimates on the generating functions}

  In this subsection,  we collect some facts on the moment generating function $G_n$ of $X_n$  which will be used later. In particular, a lower bound on  $\E(X_n m^{X_n}{\bf 1}_{\{X_n> \lambda n\}})$   given at the end of this subsection  will be helpful for the proof of Proposition \ref{p:lower}. Recall that $\E_{p}$ is the expectation associated to the Derrida--Retaux system with parameter $p$.

\begin{lemma}\label{l:basic_fact}  There exist some constants $c_{21}\in (0,1)$ and $c_i>0, \, 22\le i\le 25$ such that for any $p\in (0, p_c]$,  $n\ge 1,\ell\ge 0$ and $s\in [m, m+\frac{ c_{21}}{n}]$,
\begin{align*}
(i)&~G_n(s)\le 1+\frac{c_{22}}{2n}\le c_{22};\\
(ii)&~G_n'(s)\le c_{23};\\
(iii)&~G_n''(s)\le c_{24}n;\\
(iv)&~  \prod_{i=0}^{n-1}G_i(s)^{m-1}\le c_{25} n^2.
\end{align*}
\end{lemma}
\proof Let $p\le p_c$.  By \cite[Corollary 1]{xz_stable}, there exist constants $c_{21}\in (0,1)$ and $c_{24}>0$ such that for any $n\ge 1$ and $s\in [m,m+\frac{ 2c_{21}}{n}]$,
$$
\E_{p_c}(X_n^2 s^{X_n})\le c_{24} n.
$$
Since $G_n''(s)\le \E_p(X_n^2 s^{X_n})\le \E_{p_c}(X_n^2 s^{X_n})$, we obtain (iii).

Fix $n\ge 1$, $s\in [m,m+\frac{ c_{21}}{n}]$ and $p\in (0, p_c]$.  There exists some $s_1\in [m, s]$ such that
\begin{align*}
G_n(s)=G_n(m)+(s-m)G_n'(m)+\frac{1}{2}(s-m)^2 G_n''(s_1).
\end{align*}
By  \cite[Theorem 3]{bmxyz_questions}, there exists a constant  $c_{26}>1$ such   $\E_{p_c}(m^{X_n})\le 1+\frac{c_{26}}{2n}\le c_{26}$. So, for $p\in (0, p_c]$,
we have  $G_n(m)  \le  \E_{p_c}(m^{X_n})\le 1+\frac{c_{26}}{2n}\le c_{26}$ and
\[
G_n'(m) = \E_p (X_nm^{X_n-1}) \le \E_{p_c}(X_nm^{X_n-1}) =  \frac{1}{m(m-1)}\E_{p_c}(m^{X_n})  \le c_{27}
\]
where $c_{27}:=\frac{c_{26}}{m(m-1)}$.
 Hence for  $s\in [m,m+\frac{ c_{21}}{n}]$,
\begin{align}
\label{e:GG'} G_n(s)\le& G_n(m)+ c_{27}(s-m)+\frac{1}{2}(s-m)^2  c_{24} n\\
 \le& 1+\frac{c_{26}}{2n}+\frac{ c_{27}c_{21}}{ n} +\frac{1}{ 2n}c_{21}^2  c_{24}.
\nonumber \end{align}
Taking $c_{22}:= c_{26}+ 2c_{27}c_{21} +  c_{21}^2  c_{24}$ implies (i).

Similarly, since there exists some $s_2\in [m, s]$ such that $G_n'(s)=G_n'(m)+(s-m)G_n''(s_2)$, we get
$$
G_n'(s)\le c_{27}+(s-m) c_{24} n\le c_{27}+ c_{21}c_{24}.
$$
Then (ii) holds with $c_{23}:=c_{27}+ c_{21}c_{24}$.

It remains to prove (iv). Since  $G_n(m)\ge 1$ and $G_n'(s)\le c_{23}$   for any $n\ge 1$ and $s\in [m,m+\frac{c_{21}}{n}]$,  we have
\begin{align*}
 G_n(s)\le  G_n(m)+c_{23}(s-m)  \le G_n(m)(1+c_{23}(s-m)).
\end{align*}
Hence
$$
\prod_{i=1}^{n-1} G_i(s)^{m-1}\le  (1+c_{23}(s-m))^{(m-1)n} \prod_{i=1}^{n-1} G_i(m)^{m-1}.
$$
By \cite[Proposition 1]{bmxyz_questions}, there exists a constant $c_{28}>0$ such that $\prod_{i=1}^{n-1} [\E_{p_c}(m^{X_i})]^{m-1}\le c_{28} n^2$ for any $n\ge 1$. Since $G_i(m)\le E_{p_c}(m^{X_i})$ for $p\in (0,p_c]$, the same bound holds for $\prod_{i=1}^{n-1} G_i(m)^{m-1}$. Equation (iv) follows with $c_{25}:=c_{28} \sup_{n\ge 1}  (1+\frac{c_{23}c_{21}}{n})^{(m-1)n}$.
\qed\\

\begin{lemma}\label{l:G_n(s)>_(i)}  Set $\varepsilon:=p_c-p$.   There exist  constants $c_{29},c_{30}>0$  such that  for  any  $p\in (0, p_c)$ and  $ s\in [m, m+c_{29}\varepsilon^{1/2}]$,
$$  \prod_{n=0}^\infty G_n(s)\le c_{30} \varepsilon^{-1}.$$
\end{lemma}

\proof  Fix $p\in (0, p_c)$.    Let  $c_i>0, ~  6\le i\le 9$ be as in \eqref{e:2.19}. We  choose $c_{29}:=\min\{\frac{c_{21}}{4c_{8}}, \frac{c_{9}}{c_{8}}\}$ and let $s\in [m, m+c_{29}\varepsilon^{1/2}]$. Then
$s-m\le   \frac{c_{9}}{c_{8}}\varepsilon^{1/2}$ and so by \eqref{e:s>m_expdecay}
\begin{align*}
\sum\limits_{n> \lfloor 2c_{8} \varepsilon^{-1/2}\rfloor} (G_n(s)-1) \le & \sum\limits_{n> \lfloor 2c_{8}\varepsilon^{-1/2}\rfloor}  c_{9} c_{7}^{-1}\varepsilon^{1/2} \ee^{- \frac{1}{2}c_{6}\varepsilon^{1/2} n}\\ \le & \int_0^\infty   c_{9} c_{7}^{-1}\varepsilon^{1/2} \ee^{- \frac{1}{2}c_{6}\varepsilon^{1/2} x} \d x=c_{31},
\end{align*}
where $c_{31}:=\frac{2c_{9}}{c_{6}c_{7}}$.  It  follows that
$$\prod\limits_{n> \lfloor 2c_{8} \varepsilon^{-1/2}\rfloor } G_n(s)\le \ee^{c_{31}}.$$
On the other hand, since $s-m\le \frac{c_{21}}{4c_{8}\varepsilon^{-1/2}}$, we can apply Lemma \ref{l:basic_fact} (iv) to get
$$
\prod_{n=0}^{ \lfloor 2c_{8} \varepsilon^{-1/2}\rfloor } G_n(s)\le c_{25}(\lfloor 2c_{8} \varepsilon^{-1/2}\rfloor+1)^2\le c_{32}\varepsilon^{-1},
$$
where $c_{32}:=16c_{25} c_{8}^2$. Therefore,
$\prod_{n=0}^\infty  G_n(s)\le \ee^{c_{31}}c_{32}\varepsilon^{-1}$ which completes the proof.
\qed\\

\begin{lemma}\label{l:G_n(s)>_} Let $p\in (0, p_c]$ and write $\varepsilon:=p_c-p$.   There exist some constants $c_i>0, \, 33\le i\le 36$ such that  for any $n\ge 1$ and $p\in [p_c-\frac{c_{33}}{n^2},p_c]$,
\begin{align*}
(i)&~G_n'(m) \ge c_{34} ; \\
(ii)&~G_n''(m)\ge c_{35} n   ;\\
(iii)&~\prod_{i=0}^n G_i(m)^{m-1}\ge c_{36} n^2.
\end{align*}
\end{lemma}

\proof  (i) We can check from the proof of \cite[Lemma 2.5]{xyz_dual} that there exists a constant $c_{37}>0$ such that $\E(X_n m^{X_n})\ge \frac{1}{2(m-1)}$ for all $n\le c_{37}\varepsilon^{-1/2}$ and hence  $$G_n'(m)=\E(X_n m^{X_n-1}) \ge \frac{1}{2m(m-1)}.$$

(ii) By Lemma \ref{l:basic_fact}(i), we have $\E(m^{X_n} {\bf 1}_{\{X_n\ge 1\}})\le \E(2(m^{X_n}-1) {\bf 1}_{\{X_n\ge 1\}})=2(G(m)-1)\le \frac{c_{22}}{ n}$. So, by the Cauchy--Schwarz inequality for any $n\le c_{37} \varepsilon^{-1/2}$,
$$
\E(X_n^2 m^{X_n})\ge \frac{[\E(X_n m^{X_n})]^2}{\E(m^{X_n} {\bf 1}_{\{X_n\ge 1\}}) }\ge \frac{1}{4(m-1)^2c_{22}}n.
$$

(iii) It is a direct consequence of  \cite[Lemma 2.5]{xyz_dual}.
\qed\\

When $p=p_c$,  the following conclusions were already obtained in \cite{xyz_sustainability}, and played an important role in the proof of the sustainability probability. To obtain a sharper result,  we need  to extend it to the nearly subcritical case.

\begin{lemma} \label{f:2} The following statements  hold.

(i) There exists a constant $c_{38} >0$ which is independent of $(p,n,k)$ such that for any $p\in [0, p_c]$, $k\ge 1$ and $n\ge 1$,
$$
G_n^{(k)}(m)\le  k! n^{k-1} \ee^{c_{38} k}.
$$

(ii) There exist constants $c_{39}>0, c_{40} >0$ which are independent of $(p,n,k)$ such that for each  $k\ge 2$ there exists a constant   $c_{41}^{(k)}>0$ independent of $(p,n)$ such that for any $n\ge \ee^{ kc_{40}}$, $p\in [p_c-\frac{c_{41}^{(k)}}{n^2}, p_c]$ and any $2\le \ell\le k$,
\begin{equation}\label{e:moment_p<}
G_n^{(\ell)}(m)\ge \ell! n^{\ell-1} \ee^{-  (\ell-1)c_{39} }.
\end{equation}

(iii) Let $\lambda>0$ be a fix constant. There exist constants $c_{42}:=c_{42}(\lambda)>0$, $c_{43}:=c_{43}(\lambda)>0$ and $c_{44}:=c_{44}(\lambda)>0$ which are independent of $(p,n)$ such that for any $n\ge c_{42}$ and   $p\in   [p_c-\frac{c_{43}}{n^2}, p_c]$
$$
\E(X_n m^{X_n}{\bf 1}_{\{X_n> \lambda n\}})\ge c_{44} .
$$

\end{lemma}

\proof

 The proof follows the lines of \cite{xyz_sustainability}.

(i)  By \cite[Lemma 3.3]{xyz_sustainability}, we know that when $p=p_c$  there exists some constant $c_{38} >0$ which is independent of $(n,k)$ such that   for any $n\ge 1$ and $k\ge 1$,
$$G_n^{(k)}(m)\le  k! n^{k-1} \ee^{c_{38} k} .$$
So, by the nondecreasing  property of  $G_n^{(k)}(m)=\E((X_n)_{\downarrow k} m^{X_n-k})$  in $p$, we obtain that the above inequality holds for all $p\le p_c$.

(ii)    Let $n\ge 1$ and $p\in [p_c-\frac{c_{33}}{n^2}, p_c]$. By Lemmas  \ref{l:basic_fact}(i) and \ref{l:G_n(s)>_}(i), we have   $\E(m^{X_n} {\bf 1}_{\{X_n\ge 1\}})\le  2[G_n(m)-1]\le \frac{c_{22}}{n}$ and  $\E(X_n m^{X_n})\ge  c_{34}$.
 So, using  the H\"{o}lder inequality, we get  for each $k\ge 2$,
$$
\E(X_n^k m^{X_n})\ge \frac{[\E(X_n m^{X_n})]^k}{[\E(m^{X_n}{\bf 1}_{\{X_n\ge 1\}})]^{k-1}}\ge   c_{34}^k c_{22}^{-k+1} n^{k-1}.
$$
Choose $c_{45}:= \sup_{2\le k\le 5} \Big(\frac{2k^k m^k}{c_{34}^k c_{22}^{-k+1}}\Big)^{1/(k-1)}$ so that $c_{34}^k c_{22}^{-k+1} n^{k-1} \ge 2k^k m^k$ for any $n\ge c_{45}$ and $2\le k\le 5$. Then
\begin{align*}
2\E(X_n^k m^{X_n}{\bf 1}_{\{X_n\ge k  \}})- \E(X_n^k m^{X_n})&= \E(X_n^k m^{X_n})- 2 \E(X_n^k m^{X_n}{\bf 1}_{\{X_n< k  \}})\\ & \ge \E(X_n^k m^{X_n}) - 2k^km^k \ge 0.
\end{align*}
Therefore $\E(X_n^k m^{X_n}{\bf 1}_{\{X_n\ge k  \}})\ge \frac{1}{2}\E(X_n^k m^{X_n})$.  We also have 
$$
\E(X_n^k m^{X_n})\ge c_{34}^k c_{22}^{-k+1} n^{k-1} \ge 2 k^k m^k \Big(\frac{n}{c_{45}} \Big)^{k-1}.
$$

Set  
\begin{equation}\label{c_39}
c_{39}:=\max\Big\{ \log(c_{45}),  \log( \frac{80 c_{25}^2 m } {c_{36}^2  } ) \Big\}
\end{equation}
where $c_{25}$ is as in Lemma \ref{l:basic_fact} and $c_{36}$ is as in Lemma \ref{l:G_n(s)>_}.
 It follows immediately that if $n\ge c_{45}, p\in [p_c-\frac{c_{33}}{n^2}, p_c]$ and $2\le k\le 5$, then
 \begin{equation}\label{e:G_k<=5}
 G_n^{(k)}(m)\ge \frac{k!}{k^k m^k} \E(X_n^k m^{X_n}{\bf 1}_{\{X_n\ge k\}})\ge \frac{k!}{  k^k m^k } \cdot \frac{1}{2}\cdot  2 k^k m^k \Big(\frac{n}{c_{45}} \Big)^{k-1} \ge k! n^{k-1} \ee^{-  (k-1)c_{39} }.
 \end{equation}

 Now, we  take   
 \begin{equation} \label{c_40}
 c_{40}:= \max\{\log(c_{45}),  2,  \sup_{k\ge 6} \Big(\frac1{k} \log \frac{1}{1-2^{-1/(k-3)}}\Big),  c_{38}+c_{39}+\log(  \frac{80 c_{25}^2  }{c_{36}^2  })\}
 \end{equation} 
 and  $c_{41}^{(k)}:=c_{33}$ for each $2\le k\le 5$  (the choices of $c_{41}^{(k)}$ for large $k$ will be taken later.). By \eqref{e:G_k<=5}, we deduce that
 \eqref{e:moment_p<} holds  for $k\le 5$.

We   turn to the case $  k\ge 6$. We prove it by induction. Suppose that \eqref{e:moment_p<} holds for $k-1$. We prove it still holds for $k$.

Since, as observed in \eqref{e:Gn}, $sG_{n+1}(s)=G_n(s)^m+(s-1)G_n(0)^m$, we   obtain
\begin{align}
\nonumber mG_{n+1}^{(k)}(m)+kG_{n+1}^{(k-1)}(m)=&\sum_{(k_1,\cdots,k_m)\in \mathbb{Z}_+^m: k_1+\cdots+k_m=k} \frac{k!}{k_1!\cdots k_m!} \prod_{i=1}^m G_n^{(k_i)}(m)\\
\label{e:mG_k}\ge& [  mG_n^{(k)}(m)+k G_n^{(k-1)}(m)   ] \cdot G_n(m)^{m-1}\\
\nonumber &~~~~-[G_n(m)-m(m-1)G_n'(m)]   k \, G_n^{(k-1)}(m) \cdot G_n(m)^{m-2}\\
\nonumber &~~~+ m(m-1) \sum_{\ell=2}^{\lfloor k/2\rfloor-1} \frac{k!}{\ell!(k-\ell)!} G_n^{(\ell)}(m) \, G_n^{(k-\ell)}(m) \, \cdot  G_n(m)^{m-2}.
\end{align}
 Observe from \eqref{e:delta_n} that 
\begin{equation}\label{proofG1}
G_n(m)-m(m-1)G_n'(m) = \delta_n(m).
\end{equation}
By Lemma \ref{l:basic_fact}(iv),  $\prod\limits_{i=0}^{n-1}G_n(m)^{m-1}\le   c_{25} n^2$ for $p\le p_c$. Note that   $\E(m^{X_0} )=(m-1)\E(X_0m^{X_0})$  when $p=p_c$. Moreover
\begin{align}
 \delta_0(m)=\nonumber\E([1-(m-1)X_0]m^{X_0} )=&(1-p)-p\E([(m-1)X_0^*-1]m^{X_0^*}  )\\
\nonumber=&(1-p_c)-p_c\E([(m-1)X_0^*-1]m^{X_0^*}  )\\
\nonumber&~~~~~~~~~~~~~+(p_c-p)[1+\E([(m-1)X_0^*-1]m^{X_0^*}  )] \\
\label{e:delta_0p}=&c_{46}(p_c-p),
\end{align}
where $c_{46}:= 1+\E([(m-1)X_0^*-1]m^{X_0^*}  ) $.  By \eqref{e:recurr_delta},
$$\delta_n(m)= \delta_0(m)\prod\limits_{i=0}^{n-1}G_n(m)^{m-1}\le c_{46}(p_c-p)  c_{25} n^2.$$
As $G_n^{(k-1)}(m)\le   (k-1)! n^{k-2} \ee^{ (k-1)c_{38}}$ by (i),  we obtain that
\begin{align}\label{proofG2}
 \delta_n(m)  k \, G_n^{(k-1)}(m)   \le&  c_{46}c_{25}(p_c-p) \, k! n^{k} \ee^{ (k-1)c_{38} }  .
 \end{align}
On the other hand, by the assumption that \eqref{e:moment_p<} holds for $k-1$, we can  find some $c_{41}^{(k-1)}>0$ such that  $G_n^{(\ell)}(m)\ge \ell! n^{\ell-1} \ee^{-  (\ell-1)c_{39}}$ holds  for all $2\le \ell<k$, $n\ge n_k:=\lceil \ee^{(k-1)c_{40}}\rceil$ and $p\in [p_c-\frac{c_{41}^{(k-1)}}{n^2}, p_c]$. Hence
\begin{align}
 \sum_{\ell=2}^{\lfloor k/2\rfloor-1} \frac{k!}{\ell!(k-\ell)!} G_n^{(k-\ell)}(m)G_n^{(\ell)}(m) \ge&  \sum_{\ell=2}^{\lfloor k/2\rfloor-1}  k! n^{k-2}\ee^{-c_{39} (k-2)} \nonumber \\
=& (\lfloor k/2\rfloor-2)k! n^{k-2}\ee^{-c_{39} (k-2)} \nonumber \\
 \ge& \frac{k\cdot k!}{7}n^{k-2}\ee^{-c_{39} (k-2)}, \label{proofG3}
\end{align}
where the last inequality holds since $k\ge 6$. Plugging \eqref{proofG1}, \eqref{proofG2}, \eqref{proofG3} into \eqref{e:mG_k}, we get
\begin{align*}
mG_{n+1}^{(k)}(m)+kG_{n+1}^{(k-1)}(m)\ge& [mG_n^{(k)}(m)+kG_n^{(k-1)}(m)] \cdot G_n(m)^{m-1}\\
~~&+  k! n^{k-2} [-\ee^{c_{38} (k-1)}c_{46}  c_{25} n^2(p_c-p)+ \frac{k}{7} \ee^{-c_{39} (k-2)}] \cdot  G_n(m)^{m-2}.
\end{align*}
Take $c_{41}^{(k)}>0$, independent of $p$ and $n$, such that, say,
\[
 \frac{k}{7} \ee^{-c_{39} (k-2)} - c_{41}^{(k)} \cdot [\ee^{c_{38} (k-1)}c_{46}  c_{25}]  \ge  \frac{k}{10} \ee^{-c_{39} (k-2)}.
\]
We suppose that $c_{41}^{(k)}\le c_{33}$ (to apply Lemma \ref{l:G_n(s)>_}) and $c_{41}^{(k)}\le c_{41}^{(k-1)}$ to apply the induction hypothesis. 
Then, for $p\in [p_c-\frac{c_{41}^{(k)}}{n^2},p_c]$ and $k\ge 6$
\begin{align*}
mG_{n+1}^{(k)}(m)+kG_{n+1}^{(k-1)}(m)\ge&  [mG_n^{(k)}(m)+kG_n^{(k-1)}(m)] G_n(m)^{m-1}+  k! n^{k-2} \frac{k}{10}\ee^{-c_{39} (k-2)}.
\end{align*}
Iterating the above inequality, we get for any $n\ge n_k$,
\begin{align*}
mG_n^{(k)}(m)+kG_n^{(k-1)}(m)\ge& \left(mG_{n_k}^{(k)}(m)+kG_{n_k}^{(k-1)}(m)+\sum_{i=n_k}^{n-1}\frac{ k! i^{k-2} \frac{k}{10}\ee^{-c_{39} (k-2)}}{\prod_{j=n_k}^i G_j(m)^{m-1}}\right)\prod_{j=n_k}^{n-1}G_j(m)^{m-1}\\
\ge&\sum_{i=n_k}^{n-1}\frac{ k! i^{k-2} \frac{k}{10}\ee^{-c_{39} (k-2)}}{\prod_{j=n_k}^i G_j(m)^{m-1}} \prod_{j=n_k}^{n-1}G_j(m)^{m-1}.
\end{align*}

Since $p_c-\frac{c_{33}}{n^2}\le p \le p_c$, by Lemma \ref{l:G_n(s)>_}(iii) and  Lemma \ref{l:basic_fact}(iv) we have  $c_{36}  i^2\le \prod_{\ell=0}^iG_\ell(m)^{m-1}\le c_{25} i^2$ for all $1\le i\le n$. Therefore
$$
mG_n^{(k)}(m)+kG_n^{(k-1)}(m)\ge \sum_{i=n_k}^{n-1}  k! i^{k-2} \frac{k}{10}\ee^{-c_{39} (k-2)} \frac{c_{36}^2 n^2}{c_{25}^2 i^2}.
$$
Recall that $c_{40}\ge 2$ by \eqref{c_40} hence $\ee^{kc_{40}}\ge 2n_k$. Since  $kx^{k-4}\ge x^{k-3}-(x-1)^{k-3}$ for any $x\ge 1$ and   $k\ge 6$, we have $\sum_{i=n_k}^{n-1}    i^{k-4} \ge \frac{(n-1)^{k-3}-(n_k-1)^{k-3}  }{k}   \ge \frac{1}{2k} (n-1)^{k-3} \ge \frac{1}{4k}n^{k-3}$ for any  $n\ge \ee^{kc_{40}}$, where we used that $1-\frac{1}{n} \ge 2^{-1/(k-3)}$ by our choice of $c_{40}$ in \eqref{c_40}.
Hence for any $n\ge \ee^{kc_{40}}$,
$$
mG_n^{(k)}(m)+kG_n^{(k-1)}(m)\ge k! n^{k-1}   \frac{c_{36}^2  }{40 c_{25}^2  } \ee^{-c_{39} (k-2)}.
$$

By (i) we have $G_n^{(k-1)}(m)\le (k-1)! n^{k-2} \ee^{c_{38} (k-1)}$.
Since $c_{40}\ge c_{38}+c_{39}+\log(  \frac{80 c_{25}^2  }{c_{36}^2  })$, we have  $\ee^{kc_{40}}\ge   \frac{80 c_{25}^2  }{c_{36}^2  }\ee^{ (c_{38} +c_{39} )k}  $.
Hence for any $n\ge \ee^{c_{40} k}$,
   $$kG_n^{(k-1)}(m)\le k! n^{k-2} \ee^{c_{38} (k-1)}\le \frac{1}{2}k! n^{k-1}   \frac{c_{36}^2  }{40 c_{25}^2  }\ee^{-c_{39} (k-2)}.$$
Therefore,
$$
mG_n^{(k)}(m)  \ge  k! n^{k-1}   \frac{c_{36}^2  }{80 c_{25}^2  }\ee^{-c_{39} (k-2)}.
$$
Since $c_{39}\ge \log( \frac{80 c_{25}^2 m } {c_{36}^2  } )$ by \eqref{c_39}, we have $ \frac{c_{36}^2  }{80 c_{25}^2 m }\ee^{-c_{39} (k-2)}\ge \ee^{-c_{39}(k-1) }$ and so \eqref{e:moment_p<} holds for $k$.
It completes the proof of (ii).

(iii) Fix $\lambda>0$. By \cite[Lemma 3 (ii)]{bmxyz_questions},   $\E_{p_c}(  m^{X_n})\le m^{1/(m-1)}\le 2 $. So for $p\le p_c$, we have $\E(X_n m^{X_n})\le \E_{p_c}(X_n m^{X_n})=\frac{1}{m-1}\E_{p_c}(m^{X_n})\le \frac{m^{1/(m-1)}}{m-1}\le 2$.  Hence
$$
\E(X_n^k m^{X_n})\le \E(X_n^k m^{X_n}{\bf 1}_{\{X_n> \lambda n\}})+ 2 (\lambda n)^{k-1}.
$$

Choose $k_0\ge 2$ large enough, so that for any $k\ge k_0$, we have $k!\ge (4\lambda \ee^{c_{39} })^k$.
By (ii), we then have for any $n\ge \ee^{c_{40} k}$ and $p\in [p_c-\frac{c_{41}^{(k)}}{n^2}, p_c  ]$,
$$\E(X_n^k m^{X_n})\ge k! n^{k-1} \ee^{-c_{39}  (k-1)}\ge 4 (\lambda n)^{k-1}.$$
Hence 
$$
\E(X_n^k m^{X_n}{\bf 1}_{\{X_n> \lambda n\}}) \ge 2 (\lambda n)^{k-1}.
$$

On the other hand, by (i) we have  $\E(X_n^{k+1} m^{X_n}{\bf 1}_{\{X_n> \lambda n\}})\le  \frac{(k+1)^{k+1}}{(k+1)!}  G_n^{(k+1)}(m)\le (k+1)^{k+1} n^{k} \ee^{c_{38} (k+1)}$ for any $n\ge \frac{k+1}{\lambda}$. So, for any $n\ge \max\{ \frac{k+1}{\lambda}, \ee^{c_{40} k}\}$,
$$
\E( X_n  m^{X_n}{\bf 1}_{\{X_n> \lambda n\}})\ge \frac{ [\E(X_n^k m^{X_n}{\bf 1}_{\{X_n> \lambda n\}})]^k }{[\E(X_n^{k+1} m^{X_n}{\bf 1}_{\{X_n> \lambda n\}})]^{k-1} }\ge \frac{ [2(\lambda n)^{k-1}]^k }{[   (k+1)^{k+1} n^{k} \ee^{c_{38} (k+1)}]^{k-1}}.
$$
Choosing $k=k_0$ and  $c_{44}:= \frac{ [2\lambda^{k-1}]^{k} }{[  (k+1)^{k+1}    \ee^{c_{38}(k+1)}]^{k-1}}$, we then finish the proof of the lemma.
\qed\\

\section{Proof of Proposition \ref{p:DeltaE}}
\label{s:DeltaE}

Recall  from \eqref{e:nu_def} that $\nu_n(k,s) :=  ~s^{-k}\E(\, [ (m-1)X_n-1 ] \, s^{X_n} {\bf 1}_{\{X_n\ge k+1\}}\,)$. We start this section with a lemma. Set, as before, $\varepsilon:=p_c-p$ for $p\in [0, p_c]$.
Let $c_{21}>0$ be as in Lemma \ref{l:basic_fact} and $c_{29}>0$ be as in  Lemma \ref{l:G_n(s)>_(i)}.

 \begin{lemma}\label{e:S_{n_0,k}_sum}  Let $p\in (0,p_c)$  and $n\ge 1$. Write $\alpha:=\min\{\frac{c_{21}}{2}, c_{29}\}$ and set $t:=m+\alpha \varepsilon^{1/2}$ and $n_0:=\lfloor \varepsilon^{-1/2}\rfloor$.   Then there exist constants   $\varepsilon_0\in (0, p_c)$ and $c_{47}>1$ such that if $\varepsilon<\varepsilon_0$ then
 $$
 \sum_{k=0}^\infty \nu_0(k,t) \E(S_{n_0}^{(k,\ell)})\le   c_{47}     t^{-\ell} {\rm ~for~}\ell\ge 0.
 $$
 \end{lemma}

\proof  Fix $p\in (0,p_c)$ and  $\ell\ge 0$. Since $\alpha\le \frac{c_{21}}{2}$, we have $t-m=\alpha\varepsilon^{1/2}\le \frac{c_{21}}{2}\varepsilon^{1/2}\le \frac{c_{21}}{n_0}\le c_{21}<1$.   So, by Lemma \ref{l:basic_fact} (ii), we have $G_{n_0}'(t)\le c_{23}$ which implies, using $t(m-1)\le (m+1)(m-1)\le m^2$,
$$\nu_{n_0}(\ell,t)\le t^{-\ell}\E(\,(m-1)  X_{n_0} \, t^{X_{n_0}} {\bf 1}_{\{X_{n_0}\ge \ell+1\}}\,)\le (m-1) t^{-\ell+1} G_{n_0}'(t)\le c_{23} m^2 t^{-\ell}. $$
 On the other hand,  set $\delta_n(s):=G_n(s)-(m-1)sG_n'(s)$ as in \eqref{e:delta_n}. Then by Corollary \ref{p:pivotal00}
\begin{equation}\label{e:S_{n_0}_up}
 \sum_{k=0}^\infty \nu_0(k,t) \E(S_{n_0}^{(k,\ell)})=  \nu_{n_0}(\ell,t)  +\sum_{j=0}^{n_0-1}  \, \sum_{k=0}^\infty \,   \, \delta_j(t) mt^{-k-1}\E(t^{\xi_j}{\bf 1}_{\{\xi_j\ge k+2\}})\, \E( S_{j+1,n_0}^{(k,\ell)}  ).
\end{equation}
Hence we can rewrite \eqref{e:S_{n_0}_up} as
\begin{equation}\label{e:S_{n_0}_up1}
 \sum_{k=0}^\infty \nu_0(k,t) \E(S_{n_0}^{(k,\ell)})\le   c_{23} m^2 t^{-\ell} +\sum_{j=0}^{n_0-1}  \, \sum_{k=0}^\infty \,   \, \delta_j(t) mt^{-k-1}\E(t^{\xi_j}{\bf 1}_{\{\xi_j\ge k+2\}})\, \E( S_{j+1,n_0}^{(k,\ell)}  ).
\end{equation}
Next, since  $\delta_j''(s)= \E[(1-(m-1)X_j)X_j(X_j-1) s^{X_j-2}] \le 0$ for any $s\in [m,t]$,
\begin{align*}
\delta_j(t)\le \delta_j(m)+(t-m) \delta_j'(m)= \delta_j(m)+ \alpha \varepsilon^{1/2} \delta_j'(m).
\end{align*}
By   \eqref{e:delta_0p}, we have $\delta_0(m)=c_{46}(p_c-p)=c_{46}\varepsilon$. By Lemma  \ref{l:basic_fact}(iv), $\prod_{h=0}^{j-1}G_h(m)^{m-1}\le c_{25} j^2$ for all $j\ge 1$. So,
    $\delta_j(m)=\delta_0(m)\prod_{h=0}^{j-1}G_h(m)^{m-1}\le c_{46} \varepsilon \cdot c_{25} j^2$.
By Lemma  \ref{l:G_n(s)>_}(ii), $ G_j''(m)\ge c_{35}j$ if $\varepsilon\le \frac{c_{33}}{j^2}$.
   Hence for $j\le c_{33}^{1/2}\varepsilon^{-1/2}$,
        \begin{align*}
        \delta_j'(m)=&-\E([(m-1)X_j-1]X_j m^{X_j-1}{\bf 1}_{\{ X_j\ge 1\}})\le - \E((X_j-1)X_j m^{X_j-1}{\bf 1}_{\{ X_j\ge 1\}})\\
        =& -m G_j''(m) \le -m c_{35} j.
        \end{align*}
          So,   writing $c_{48}:= \min\{ \frac{m}{ c_{46}c_{25} } \alpha   c_{35}, c_{33}^{1/2},\frac12\}$,  we have for $j\le c_{48}\varepsilon^{-1/2}$,
$$
\delta_j(t)\le c_{46}c_{25}\varepsilon j^2-\alpha  \varepsilon^{1/2}mc_{35} j= j \varepsilon^{1/2} [ c_{46}c_{25} \varepsilon^{1/2} j-m \alpha   c_{35}]\le 0.
$$
Therefore, \eqref{e:S_{n_0}_up1} becomes
\begin{align*}
 \sum_{k=0}^\infty \nu_0(k,t) \E(S_{n_0}^{(k,\ell)})\le&  c_{23} m^2 t^{-\ell} +\sum_{ c_{48}\varepsilon^{-1/2}<j<n_0}   \,  \delta_j(t) \sum_{k=0}^\infty \,   \, mt^{-k-1}\,  \E(t^{\xi_j}{\bf 1}_{\{\xi_j\ge k+2\}})   \, \E( S_{j+1,n_0}^{(k,\ell)}  )\\
 \le&  c_{23} m^2 t^{-\ell} +\sum_{ c_{48}\varepsilon^{-1/2}<j<n_0}   \,  \E(t^{\xi_j}{\bf 1}_{\{\xi_j\ge 2\}})  \sum_{k=0}^\infty \,   \,    t^{-k}\, \E( S_{j+1,n_0}^{(k,\ell)}  ),
\end{align*}
where the last inequality holds since  $\delta_j(s)\le 1$ and $t>m$.

 On the other hand,  by Lemma \ref{l:basic_fact}(i) and  $t\in [m, m+\frac{c_{21}}{n_0}]$, we have $\E(t^{X_{j+1}} {\bf 1}_{\{X_{j+1}\ge  1\}})\le 2(G_{j+1}(t)-1)\le  \frac{2c_{22}}{j+1}  $  and $\P(X_j\ge 1)\le G_j(m)-1\le  \frac{c_{22}}{2j}\le \frac{1}{4}$  for any $c_{48}\varepsilon^{-1/2}<j< n_0$ and  $p\in [p_c-\varepsilon_0, p_c)$, where $\varepsilon_0:=\frac{c_{48}^2}{4c_{22}^2}$.  In view of \eqref{e:recur_xi},

$$\E(t^{\xi_j}{\bf 1}_{\{\xi_j\ge  2\}})\le \frac{\E(t^{X_{j+1}+1} {\bf 1}_{\{X_{j+1}\ge  1\}}) }{\P(X_j=0)}\le \frac{(m+1) (G_{j+1}(t)-1)}{ 1-\P(X_j\ge 1)}\le \frac{8m c_{22}}{j}.$$
It follows immediately,
 $$
 \sum_{k=0}^\infty \nu_0(k,t) \E(S_{n_0}^{(k,\ell)})\le   c_{23} m^2 t^{-\ell} ~ +  ~8m   c_{22} ~\sum_{  c_{48}\varepsilon^{-1/2}<j<n_0}  j^{-1} \, \sum_{k=0}^\infty \,   \,    t^{-k}   \, \E( S_{j+1,n_0}^{(k,\ell)}  ).
$$

By Corollary \ref{l:sum_s^{-k}_S_n_k} and $t\ge m$, we have $ \sum_{k=0}^\infty \,   \,    t^{-k}   \, \E( S_{j+1,n_0}^{(k,\ell)}  )\le   t^{-\ell} \prod_{h=j+1}^{n_0-1}G_h(t)^{m-1}$. By
Lemma \ref{l:G_n(s)>_(i)}, we have $\prod_{h=0}^\infty G_h(t)^{m-1}\le c_{30} \varepsilon^{-1}$ since $0\le t-m=\alpha\varepsilon^{1/2}\le c_{29}\varepsilon^{1/2}$. By Lemma \ref{l:G_n(s)>_}(iii),
 we have $\prod_{h=0}^{j-1} G_h(t)^{m-1}\ge \prod_{h=0}^{\min\{ j-1,~ (c_{33}/ \varepsilon)^{1/2}\}} G_h(m)^{m-1}\ge    c_{36} (\min\{ j,~ (c_{33}/ \varepsilon)^{1/2}\})^2$. Writing $c_{49}:=\frac{c_{30}}{c_{36}\min\{c_{48}^2, c_{33}\}}$, we then get for any $j\ge c_{48} \varepsilon^{-1/2}$,
 \begin{equation}\label{e:mult_moment t>m}
 \prod_{h=j}^{\infty}G_h(t)^{m-1}\le  \frac{c_{30} \varepsilon^{-1}}{ c_{36} (\min\{ j,~ (c_{33}/ \varepsilon)^{1/2}\})^2}\le c_{49}.
 \end{equation}
We deduce that
$$\sum_{k=0}^\infty \,   \,    t^{-k}   \, \E( S_{j+1,n_0}^{(k,\ell)}  )\le  c_{49} t^{-\ell}.$$
    Therefore,
 \begin{align*}
 \sum_{k=0}^\infty \nu_0(k,t) \E(S_{n_0}^{(k,\ell)})\le&   c_{23} m^2 t^{-\ell} ~ +  ~8m   c_{22} ~ \sum_{ c_{48}\varepsilon^{-1/2}<j<n_0}    j^{-1}  c_{49}     t^{-\ell} \\
  \le&  c_{23} m^2 t^{-\ell}   +  8m   c_{22} \cdot n_0  \cdot  c_{48}^{-1}\varepsilon^{1/2}  \cdot c_{49}    t^{-\ell}.
 \end{align*}
 The lemma follows from noting that $n_0\le \varepsilon^{-1/2}$ and setting $c_{47}:= c_{23} m^2+8m   c_{22} c_{48}^{-1} c_{49}$.
  \qed\\

We can then deduce the proof of Proposition \ref{p:DeltaE}. \\

{\it Proof of Proposition \ref{p:DeltaE}}.
Let $p\in (0,p_c)$, $\alpha:=\min(\frac{c_{21}}{2},c_{29})$, $t=m+\alpha \varepsilon^{1/2}$, $n_0:=\lfloor \varepsilon^{-1/2}\rfloor$ as in Lemma \ref{e:S_{n_0,k}_sum}.  Suppose that $\varepsilon=p_c-p<\varepsilon_0$ where $\varepsilon_0$ is as in Lemma \ref{e:S_{n_0,k}_sum}.  Fix $n\ge n_0$.    Then   $\E(S_n^{(k,\ell)})=\sum_{u=0}^{\infty} \E(S_{n_0}^{(k,u)}\E(S_{n_0, n}^{(u,\ell)})$ by \eqref{e:5.7}. Hence by the Fubini Theorem,
\begin{align*}
 \sum_{k=0}^\infty \nu_0(k,t) \E(S_n^{(k,\ell)})=& \, \sum_{k=0}^\infty \nu_0(k,t) \sum_{u=0}^{\infty} \E(S_{n_0}^{(k,u)})\E(S_{n_0, n}^{(u,\ell)}) \\
 =& \, \sum_{u=0}^{\infty} \E(S_{n_0, n}^{(u,\ell)})  \left(\sum_{k=0}^\infty \nu_0(k,t)\E(S_{n_0}^{(k,u)})\right).
\end{align*}
 By Lemma \ref{e:S_{n_0,k}_sum}, $\sum_{k=0}^\infty \nu_0(k,t) \E(S_{n_0}^{(k,u)})\le     c_{47} t^{-u}$ for any $u\ge 0$.  Hence
 \begin{equation}
 \label{e:nu_0_S_n_step1}  \sum_{k=0}^\infty \nu_0(k,t) \E(S_n^{(k,\ell)}) \le  \,  c_{47}  \sum_{u=0}^{\infty}   t^{-u}  \E(S_{n_0, n}^{(u,\ell)}).
\end{equation}
By Corollary \ref{l:sum_s^{-k}_S_n_k}, we have $ \sum_{u=0}^{\infty}   t^{-u}  \E(S_{n_0, n}^{(u,\ell)})\le (\frac{m}{t})^{n-n_0} t^{-\ell} \prod_{j=n_0}^{n-1} G_j(t)^{m-1}$. Hence \eqref{e:nu_0_S_n_step1} becomes
$$
\sum_{k=0}^\infty \nu_0(k,t) \E(S_n^{(k,\ell)}) \le  c_{47} (\frac{m}{t})^{n-n_0} t^{-\ell} \prod_{j=n_0}^{n-1} G_j(t)^{m-1}.
$$
By \eqref{e:mult_moment t>m}, recalling that $c_{48}\le \frac12$, we have  $\prod_{j=n_0}^{\infty} G_j(t)^{m-1}\le c_{49}$. Hence
$$
\sum_{k=0}^\infty \nu_0(k,t) \E(S_n^{(k,\ell)}) \le  c_{47} c_{49}   (\frac{m}{t})^{n-n_0} t^{-\ell},
$$
which implies \eqref{e:exp_nu_S}.\hfill
$\Box$

\section{Proof of Proposition \ref{p:lower}}
\label{s:lower}

\subsection{Further estimates on $\E(S_n^{(k,\ell)})$}
\label{s:prelim_lb}

We collect in this section some estimates needed that will be used in the proof of Proposition \ref{p:lower}.

\begin{lemma}  \label{l:sum-ell}
There exists a   constant $c_{50}>0$ such that for any $p\in (0,p_c]$,  $k\ge 0$ and $n \ge 1$,  $$ \sum_{\ell=0}^\infty (\ell+1) m^\ell \E(S^{(k, \ell)}_n) \le c_{50} \, (k+1) \, m^k\, n^2  .$$   \end{lemma}

\begin{proof}  By   \eqref{e:5.7}, $\E(S_{n+1}^{(k,\ell)})= m\, \sum_{j=0}^{\ell+1} \E(S_n^{(k, j)}) \, \P(\xi_n= \ell+1-j)$, so that
\begin{align*}  b_{n+1}& :=  \sum_{\ell=0}^\infty (\ell+1) m^\ell \E(S^{(k, \ell)}_{n+1})
\\
&=  \sum_{\ell=0}^\infty (\ell+1) m^\ell \, m\, \sum_{j=0}^{\ell+1} \E(S_n^{(k, j)}) \, \P(\xi_n= \ell+1-j)
\\
&=   \sum_{j=0}^\infty \E(S_n^{(k, j)}) \sum_{h=1\vee j}^\infty h \,m^h \, \P(\xi_n= h-j)
\\
&=   \E(S_n^{(k, 0)}) \sum_{h=1}^\infty h \,m^h \, \P(\xi_n= h) +
  \sum_{j=1}^\infty \E(S_n^{(k, j)}) \sum_{h= j}^\infty h \,m^h \, \P(\xi_n= h-j)
 \\
 &=   \E(S_n^{(k, 0)}) \E(\xi_n m^{\xi_n} ) +    \sum_{j=1}^\infty \E(S_n^{(k, j)}) \E[(j+\xi_n) m^{j+\xi_n}] .
 \end{align*}
By \eqref{e:positive},  $(m-1)\E(X_n m^{X_n})\le \E[m^{X_n}]$ hence, by \eqref{e:recur_xi},
 \begin{equation}\label{e:G_xi}
 \E(\xi_n m^{\xi_n} )=  (m-1)\E(X_n m^{X_n}) \E( m^{X_n})^{m-2} \le  G_n(m)^{m-1}.
 \end{equation}
 It implies
  $$b_{n+1}\le G_n(m)^{m-1} \Big( \E(S_n^{(k, 0)}) +  \sum_{j=1}^\infty \E(S_n^{(k, j)}) (j+1) m^{j} \Big)= G_n(m)^{m-1} b_n. $$
  We conclude by noting  that $b_0=(k+1) m^k$ and $\prod_{i=0}^{n-1} G_i(m)^{m-1} \le c_{25} n^2$ by Lemma \ref{l:basic_fact}(iv).
  \end{proof}

\begin{lemma}\label{l:sum<un_mid} There exist constants $c_{51}, c_{52}>0$ such that for any  $p\in (0,p_c]$,   $1\le M\le \tfrac{1}{2}n$, $k\ge 0$ and $\ell\ge 0$,
$$
\E(S_n^{(k,\ell)})\le \E(S_M^{(k, n-M+\ell)})m^{n-M}+c_{51}(\frac{n}{M})^{c_{52}}(k+1)m^{k-\ell}  \frac{n}{n+\ell}.
$$
 \end{lemma}

\begin{proof} Fix   $p\in (0,p_c]$,   $1\le M\le \tfrac{1}{2}n$, $k\ge 0$ and $\ell\ge 0$.   By  \eqref{e:5.7}, for any $k, \ell\ge 0$,
\begin{align*}   \E(S_n^{(k, \ell)})&= \sum_{j=0}^{n-M+\ell} \E(S_M^{(k, j)}) \E (S_{M, n}^{(j, \ell)})
\\
&=\sum_{j=0}^{n-M+\ell-1} \E(S_M^{(k, j)}) \E (S_{M, n}^{(j, \ell)})+ \E(S_M^{(k, n-M+\ell)}) \E (S_{M, n}^{(n-M+\ell, \ell)}).
\end{align*}
Since  $\E (S_{M,n}^{(n-M+\ell, \ell)})\le m^{n-M}$, we have
$ \E(S_M^{(k, n-M+\ell)}) \E (S_{M, n}^{(n-M+\ell, \ell)})\le  \E(S_M^{(k, n-M+\ell)}) m^{n-M}$. So,
 \begin{equation} \label{Skj-m}  \E(S_n^{(k, \ell)}) \le m^{n-M}  \E(S_M^{(k, n-M+\ell)})+ \sum_{j=0}^{n-M+\ell-1} \E(S_M^{(k, j)}) \E (S_{M, n}^{(j, \ell)})   .
 \end{equation}
Hence we only need  to bound the second term in the RHS of \eqref{Skj-m}. By definition,
 \begin{equation} \E (S_{M,n}^{(j, \ell)})= m^{n-M} \P\Big( j+\xi_M+...+\xi_{n-1}=n-M +\ell, \, {\mathcal E}_{j, M, n}\Big), \label{S_Mn}     \end{equation}

\noindent with $${\mathcal E}_{j, M, n}:= \{j+ \xi_M+...+\xi_i\ge i-M+1, \forall M\le i \le n-1\}.$$
 For   $j\le n-M+\ell-1$,  there  necessarily exists at least one index $i\ge M$ in the probability term of \eqref{S_Mn} such that $\xi_i\ge 1$. So, writing  $\Theta:= \#\{M\le i < n: \xi_i \ge 1\}$, we have for any $j\le n-M+\ell-1$,
  \begin{equation}
   \E (S_{M,n}^{(j, \ell)})= A_{\eqref{Smn-2cases}} + B_{\eqref{Smn-2cases}}, \label{Smn-2cases}
   \end{equation}

 \noindent with \begin{align*} A_{\eqref{Smn-2cases}} &:=  m^{n-M}    \P\Big( j+\xi_M+...+\xi_{n-1}=n-M +\ell, \, {\mathcal E}_{j, M, n}, \, \Theta=1\Big) , \\
  B_{\eqref{Smn-2cases}} &:=  m^{n-M}    \P\Big( j+\xi_M+...+\xi_{n-1}=n-M +\ell, \, {\mathcal E}_{j, M, n}, \, \Theta\ge 2\Big).  \end{align*}

Let us control the contribution of the term $ A_{\eqref{Smn-2cases}}$  to the sum in \eqref{Skj-m}. On the event of the probability term in $ A_{\eqref{Smn-2cases}}$, if $\xi_i$ is the only nonzero term among all $\xi_M, ..., \xi_{n-1}$, then necessarily $j\ge i-M$ by the definition of $ {\mathcal E}_{j, M, n}$.
By Theorem \ref{t:sus_upper_bound}, we have $\P(X_i\ge a)\le \P_{p_c}(X_i\ge a)\le \frac{c_{5}}{(i+a)^2}m^{-a}$ for any $i\ge 1$ and $a\ge 1$, which implies $\P(\xi_i\ge 1)\le   m\P(X_i\ge 1)\le \frac{ c_{5}}{(i+1)^2}$ and, recalling \eqref{e:recur_xi}, for any $a\ge 2$,
 $$
 \P(\xi_i\ge a)\le \frac{\P(X_{i+1}\ge a-1)}{\P(X_i=0)}\le  \frac{c_{5}}{\P(X_i=0)(i+a)^2}m^{-a+1}. 
 $$
  Set $c_{53}:=\frac{4m c_{5}}{\min_{h\ge 0}\P_{p_c}(X_h=0) }\in (0,\infty)$. Then we have for any $a\ge 1$ and $i\ge 1$,
 \begin{equation}\label{e:xi>a_upper}
 \P(\xi_i\ge a)\le \frac{c_{53}}{(i+a)^2} m^{-a}.
 \end{equation}
An elementary calculation gives  that for any $M\ge 1$, $j\ge 0$ and $a\ge 1$,
 \begin{equation}\label{e:sum_a+i square}
 \sum_{i=M}^{M+j} \frac{1}{(i+a)^2}\le  \frac{1}{M-1+a}-\frac{1}{M+j+a}\le  \frac{j+1}{M(M+j+a)}.
 \end{equation}
 Noting also that  $n-M+\ell-j\ge 1$, we get
 \begin{align*}  A_{\eqref{Smn-2cases}}
 &\le    m^{n-M}  \sum_{i=M}^{M+j} \P(j+\xi_i=n-M+\ell)
 \\
 &\le   m^{n-M} \,  \sum_{i=M}^{M+j}  \frac{c_{53}}{(i+n-M+\ell-j)^2} m^{-(n-M+\ell-j)}
  \\
 & \le \frac{c_{53}   }{M(n+\ell)} (j+1) m^{j-\ell}.  \end{align*}

 \noindent Consequently,
 \begin{align*}     \sum_{j=0}^{n-M+\ell-1} \E(S_M^{(k, j)})  \times A_{\eqref{Smn-2cases}}   \le  \frac{c_{53}}{M(n+\ell)} \sum_{j=0}^{n-M+\ell-1} \E(S_M^{(k, j)})    \,  m^{j-\ell}\,    (j+1).   \end{align*}
By  Lemma \ref{l:sum-ell}, we have $\sum_{j=0}^{\infty} \E(S_M^{(k, j)})    \,  m^j\,    (j+1)\le c_{50} (k+1) m^{k}  M^2 $. Hence
  \begin{equation}     \sum_{j=0}^{n-M+\ell-1} \E(S_M^{(k, j)})  \times A_{\eqref{Smn-2cases}}   \le  c_{53}c_{50} \frac{M}{n+\ell} (k+1) m^{k-\ell}. \label{Theta=1} \end{equation}

Consider now the case $\Theta\ge 2$.  Let $c_{21}$ be as in  Lemma \ref{l:basic_fact}  and let $s\in [m, m+\frac{c_{21}}{n}]$. By discussing the value of    $\Theta=q\ge 2$ and letting $i_q>i_{q-1}>...>i_1\ge M$ be the indices for which $\xi_\cdot$ does not vanish,  we   obtain that (noting as before   $i_1 \le j+M$) \begin{align*} B_{\eqref{Smn-2cases}}   & \le  m^{n-M} \sum_{q=2}^\infty \sum_{i_1=M}^{j+M} \sum_{r\ge 1} \P(\xi_{i_1}=r)  \Psi_{i_1,q}(j,r),
\end{align*}
$$
\Psi_{i,q}(j,r):=    \sum_{i<i_2<...< i_q< n} \P\Big( j+r+ \xi_{i_2}+...+\xi_{i_q}=n-M +\ell, \, \xi_{i_2}\ge 1, ..., \, \xi_{i_q}\ge 1\Big) .
$$
\noindent  Set $a:=(\frac{2n+ 2\ell-M}{4}-j)\vee 1$. We observe that $\Psi_{i_1,q}(j,r)\le \Psi_{M,q}(j,r)$ for any $i_1\ge M$. By \eqref{e:xi>a_upper}, we have
 $\P(\xi_{i_1}=r) \le  c_{53} (i_1+r)^{-2} m^{-r}$  for all $r\ge 1$.    Hence
\begin{align*}  B_{\eqref{Smn-2cases}}   & \le \, c_{53} m^{n-M} \sum_{q=2}^\infty \sum_{i_1=M}^{M+j}  \sum_{r\ge 1} \frac{1}{(i_1+r)^2} m^{-r}  \Psi_{M,q}(j,r) \\
 &\le   c_{53} m^{n-M}  \sum_{q=2}^\infty  \left(\sum_{i_1=M}^{M+j}  \sum_{ r\ge  a } \frac{1}{(i_1+a)^2} m^{-r}  \Psi_{M,q}(j,r)+ \sum_{i_1=M}^{M+j}  \sum_{1\le r< a } \frac{1}{i_1^2} m^{-r}  \Psi_{M,q}(j,r)    \right).
  \end{align*}
 By \eqref{e:sum_a+i square},    $\sum_{i_1=M}^{M+j}  \frac{1}{(i_1+a)^2}\le  \frac{j+1}{M(M+j+a)} \le \frac{2(j+1)}{M(n+\ell)}$ since $a\ge \frac{2n+ 2\ell-M}{4}-j$. So, using the  Fubini theorem we  get
 \begin{equation}\label{e:B_two_sum}
 B_{\eqref{Smn-2cases}}  \le  c_{53} m^{n-M}  (j+1)   \left(  \frac{2}{M(n+\ell)} \sum_{q=2}^\infty \sum_{ r\ge a }  m^{-r}  \Psi_{M,q}(j,r)+ \frac{1}{M^2} \sum_{q=2}^\infty  \sum_{1\le r< a }   m^{-r}  \Psi_{M,q}(j,r)   \right).
 \end{equation}

We need to  compute $\sum_{q=2}^\infty \sum_{ r\ge a }  m^{-r}  \Psi_{M,q}(j,r)$ and  $ \sum_{q=2}^\infty\sum_{1\le r< a }   m^{-r}  \Psi_{M,q}(j,r)$. We consider the first term. By the independence of $\xi_t, t>M$, we obtain
 \begin{align*}
&  \sum_{r\ge a} m^{-r} \Psi_{M,q}(j,r) \\ = &    \sum_{M<i_2<...< i_q< n}  \sum_{r\ge a} m^{-r}  \P\Big( j+r+ \xi_{i_2}+...+\xi_{i_q}=n-M +\ell, \, \xi_{i_2}\ge 1, ..., \, \xi_{i_q}\ge 1\Big)\\
 \le&   \sum_{M<i_2<...< i_q< n} m^{-(n-M+\ell-j)} \E(m^{ \xi_{i_2}+...+\xi_{i_q} } {\bf 1}_{\{  \xi_{i_2}\ge 1, ..., \, \xi_{i_q}\ge 1  \}})\\
 =& m^{-(n-M+\ell-j)}  \sum_{M<i_2<...< i_q< n}  \prod_{h=2}^q \E(m^{ \xi_{i_h}} {\bf 1}_{\{  \xi_{i_h}\ge 1 \}})\\
 \le& \frac{m^{-(n-M+\ell-j)} }{(q-1)!} \big(\sum_{t=M+1}^{n-1} \E[m^{\xi_t} 1_{\{\xi_t\ge 1\}}]\big)^{q-1}.
 \end{align*}
 By     \eqref{e:xi>a_upper},
 \begin{equation}\label{e:m_xi_t}
 \E[m^{\xi_t} 1_{\{\xi_t\ge 1\}}]\le \sum_{b=1}^\infty m^b \cdot \frac{c_{53}}{(t+b)^2} m^{-b} \le \frac{c_{53}}{t}.
 \end{equation}
 Therefore
  \begin{align*}   \sum_{q=2}^\infty \sum_{ r\ge a }  m^{-r}  \Psi_{M,q}(j,r)
 &\le
 m^{-(n-M+\ell-j)}  \sum_{q=2}^\infty \frac{1}{(q-1)!} \big(\sum_{t=M+1}^{n-1} \E[m^{\xi_t} 1_{\{\xi_t\ge 1\}}]\big)^{q-1}
\\
 &\le m^{-(n-M+\ell-j)}  \sum_{q=2}^\infty \frac1{(q-1)!} \big(\sum_{t=M+1}^{n-1} \frac{c_{53}}{t}\big)^{q-1}
 \\
 &\le m^{-(n-M+\ell-j)}    (\frac{n}{M})^{c_{53}}.
 \end{align*}

 We turn to the second sum in \eqref{e:B_two_sum}. We note that $\sum_{1\le r< a }   m^{-r}  \Psi_{M,q}(j,r)=0$ if $a=1$ and thus consider the case $a=\frac{2n+ 2\ell-M}{4}-j> 1$. It implies $n-M+\ell-j-r\ge n-M+\ell-j-a= n-M+\ell-\frac{2n+ 2\ell-M}{4}=\frac{n+\ell}{2}-\frac{3M}{4}\ge \frac{n+\ell}{8}$ since $M\le \frac{n}{2}$. Hence
 \begin{align*}
&  \sum_{1\le r< a }   m^{-r}  \Psi_{M,q}(j,r)\\
=&  \sum_{M<i_2<...< i_q< n}  \sum_{1\le r< a} m^{-r}  \P\Big( j+r+ \xi_{i_2}+...+\xi_{i_q}=n-M +\ell, \, \xi_{i_2}\ge 1, ..., \, \xi_{i_q}\ge 1\Big)\\
 \le&   m^{-(n-M+\ell-j)} \frac{8}{n+\ell} \sum_{M<i_2<...< i_q< n}  \E((\xi_{i_2}+...+\xi_{i_q} )   m^{ \xi_{i_2}+...+\xi_{i_q} } {\bf 1}_{\{  \xi_{i_2}\ge 1, ..., \, \xi_{i_q}\ge 1  \}})\\
 \le&  m^{-(n-M+\ell-j)} \frac{8}{n+\ell}  \frac{1 }{(q-2)!}\left( \sum_{t=M+1}^{n-1} \E(\xi_t m^{\xi_t})  \right)\left(\sum_{t=M+1}^{n-1} \E[m^{\xi_t} 1_{\{\xi_t\ge 1\}}]\right)^{q-2}.
 \end{align*}
By \eqref{e:G_xi} and Lemma \ref{l:basic_fact}(i),
\[
\E(\xi_t m^{\xi_t}) \le c_{22}^{ m-1}.
\]
Moreover $\E[m^{\xi_t} 1_{\{\xi_t\ge 1\}}]\le \frac{c_{53}}{t}$ by \eqref{e:m_xi_t}. We obtain
$$
\sum_{1\le r< a }   m^{-r}  \Psi_{M,q}(j,r)\le  m^{-(n-M+\ell-j)} \frac{8}{n+\ell}  \frac{c_{22}^{m-1} n }{(q-2)!} \left(\sum_{t=M+1}^{n-1} \frac{c_{53}}{t}\right)^{q-2}.
$$
Hence
 \begin{align*}   \sum_{q=2}^\infty \sum_{1\le r< a }  m^{-r}  \Psi_{M,q}(j,r)
 &\le
 m^{-(n-M+\ell-j)}  \frac{8c_{22}^{m-1} n}{n+\ell}   \sum_{q=2}^\infty\frac{1 }{(q-2)!} \left(\sum_{t=M+1}^{n-1} \frac{c_{53}}{t}\right)^{q-2}
 \\
 &\le m^{-(n-M+\ell-j)}   \frac{8c_{22}^{ m-1} n}{n+\ell}  (\frac{n}{M})^{c_{53}}.
 \end{align*}
Going back to \eqref{e:B_two_sum}, we get
 \begin{align*}
  B_{\eqref{Smn-2cases}}  \le&  c_{53} m^{n-M}  (j+1) \left(\frac{1}{M^2} m^{-(n-M+\ell-j)}   \frac{8c_{22}^{ m-1} n}{n+\ell}  (\frac{n}{M})^{c_{53}}+\frac{2}{M(n+\ell)}m^{-(n-M+\ell-j)}    (\frac{n}{M})^{c_{53}}\right)\\
  \le& c_{54} m^{j-\ell} (j+1) \frac{n}{M^2(n+\ell)}(\frac{n}{M})^{c_{53}},
 \end{align*}
 where $c_{54}:=c_{53}(8c_{22}^{m-1}+1)$.

Using Lemma \ref{l:sum-ell} again, we obtain
   \begin{align}\label{e:Theta=2}   \sum_{j=0}^{n-M+\ell-1} \E(S_M^{(k, j)})  \times B_{\eqref{Smn-2cases}}
&\le  c_{54}c_{50}  (\frac{n}{M})^{c_{53}} (k+1) m^{k-\ell} \frac{n}{n+\ell}.
  \end{align}
In view of  \eqref{Smn-2cases}, \eqref{Theta=1} and \eqref{e:Theta=2}, we get
$$
\sum_{j=0}^{n-M+\ell-1} \E(S_M^{(k, j)})\E(S_{M,n}^{(j,\ell)})\le  (c_{54}+ c_{53})c_{50}  (\frac{n}{M})^{c_{53}} (k+1)m^{k-\ell}  \frac{n}{n+\ell}.
$$
We combine it with \eqref{Skj-m} to complete the proof of the lemma.
\end{proof}

\begin{lemma}\label{l:sum<un}  There exists a constant $c_{55} >0$ such that for any $p\in (0, p_c]$,  $n\ge 1$, $ k\ge 0$ and $\ell\ge 0$,

 \begin{equation}   \label{eq-small-sum}     \E(S_n^{(k, \ell)}) \le  c_{55}(k+1) m^{k-\ell}\frac{n}{n+\ell}. \end{equation}  \end{lemma}

\begin{proof}  Let $n=1$. If $0\le k\le \ell+1$, then by \eqref{e:S0_S1}
$$\E(S_n^{(k,\ell)})=m\P(\xi_0=\ell-k+1)\le \frac{m^{k-\ell}}{\ell-k+2}c_{56}, $$
where $c_{56}:=\E((\xi_0+1)m^{\xi_0})$.
An elementary computation gives  $ \frac{ (k+1)(\ell-k+2  )}{\ell+1} \ge 1$  for any $\ell, k\in \mathbb{Z}$ with  $0\le k\le \ell+1$. It implies that for $n=1$ and $0\le k\le \ell+1$
\begin{equation}\label{e:S_nkl_1}
\E(S_n^{(k, \ell)}) \le  c_{56}(k+1) m^{k-\ell}\frac{n}{n+\ell}.
\end{equation}
If $n=1$ and $k>\ell+1$, then $S_n^{(k,\ell)}=0$. So, \eqref{e:S_nkl_1}  holds for $n=1$ and all $k,\ell\ge 0$.

Next, consider  $n\ge 2$, $k\ge 0$ and $\ell\ge 0$.   For each $h\in \mathbb{Z}^+$, set $M_h:= \lfloor  2^{-h} n\rfloor$ and $\ell_{h}:=n-M_{h}+\ell$. Write $h^*$ for the unique positive integer which satisfies $M_{h^*}=1$. Then $2\le \frac{M_h}{M_{h+1}}\le 3$ for any $0\le h< h^*$.
Applying Lemma \ref{l:sum<un_mid}, we obtain for each $0\le h<   h^*$,
\begin{align*}
\E(S_{M_h}^{(k,\ell_h)}) &\le \E(S_{M_{h+1}}^{(k, M_h-M_{h+1}+\ell_h)})m^{M_h-M_{h+1}}+c_{51}(\frac{M_h}{M_{h+1}})^{c_{52}}(k+1)  m^{k-\ell_h}\frac{M_h}{M_h+\ell_h}\\
&\le  \E(S_{M_{h+1}}^{(k,  \ell_{h+1})})m^{\ell_{h+1}-\ell_{h}}+c_{57} (k+1) m^{k-\ell_{h}}\frac{2^{-h}n}{n+\ell},
\end{align*}
where $c_{57}:=c_{51}3^{c_{52}}$.
It follows that
$$
m^{\ell_h}\E(S_{M_h}^{(k,\ell_h)}) \le \E(S_{M_{h+1}}^{(k,  \ell_{h+1})})m^{\ell_{h+1}}+c_{57}(k+1) m^k \frac{2^{-h}n}{n+\ell}  .
$$

Iteratively using the above inequality, we obtain
\begin{align*}
m^{\ell_0}\E(S_{M_0}^{(k,\ell_0)}) \le& \E(S_{M_{h^*}}^{(k,  \ell_{h^*})})m^{\ell_{h^*}}+   c_{57} (k+1) m^k \sum_{h=0}^{h^*-1} \frac{2^{-h}n}{n+\ell}\\
\le& \E(S_{M_{h^*}}^{(k,  \ell_{h^*})})m^{\ell_{h^*}}+   2c_{57} (k+1) m^k \frac{n}{n+\ell}.
\end{align*}

Note that $M_0=n$   and $\ell_0=\ell$ hence $m^{\ell_0}\E(S_{M_0}^{(k,\ell_0)})=m^\ell \E(S_n^{(k,\ell)})$. Since $ M_{h^*}=1$ and $ \ell_{h^*}=n-1+\ell$, we can use \eqref{e:S_nkl_1} to get $\E(S_{M_{h^*}}^{(k,  \ell_{h^*})})\le c_{56} (k+1) m^{k-\ell_{h^*}}\frac{1}{n+\ell}$. So,
\begin{align*}
 m^\ell \E(S_n^{(k,\ell)}) &\le   c_{56} (k+1) m^k\frac{1}{n+\ell}+  2 c_{57} (k+1) m^{k}\frac{n}{n+\ell}.
\end{align*}
We choose $c_{55}:=c_{56}+ 2 c_{57}$ which completes
 the proof of the lemma.
 \end{proof}

\subsection{Proof of Proposition \ref{p:lower}}
\label{s:lower1}

Let $\lambda>0$ be a fixed constant. By Lemma \ref{f:2},    there exist constants $c_{42}:=c_{42}(\lambda)>0$, $c_{43}:=c_{43}(\lambda)>0$ and $c_{44}:=c_{44}(\lambda)>0$ which are independent of $(p,n)$ such that for any $n\ge c_{42}$ and   $p\in   [p_c-\frac{c_{43}}{n^2}, p_c]$
\begin{equation}\label{e:x>an}
\E(X_n m^{X_n}{\bf 1}_{\{X_n> \lambda n\}})\ge c_{44} .
\end{equation}
Let  $c_{55}>0$ be as in Lemma \ref{l:sum<un}.  Set
$$L:=\inf\{h\ge 0: \E_{p_c}(X_0^3 m^{X_0}{\bf 1}_{\{X_0\ge h+1\}})\le \frac{c_{44}}{6c_{55}(m-1)}\}.$$
 By choosing $c_{44}>0$ smaller if necessary, we can suppose that $L\ge 1$. By the definition of $L$, we also have  $\P(X_0^*=L)>0$.

Now we take $c_{16}:=\min\{c_{43}, \frac{c_{44}}{6c_{46}c_{25}}\}$, where $c_{46}$ is as in \eqref{e:delta_0p}.  Fix  $n\ge c_{42}$ and   $p\in   [p_c-\frac{c_{16}}{n^2}, p_c]$. Then $0\le p_c-p\le  \frac{c_{16}}{n^2}\le \frac{c_{43}}{n^2}$.  By \eqref{e:positive} and \eqref{e:x>an},  for any $0\le \ell\le \lambda n$,
\begin{align*}
m^{\ell} \mu_n(\ell) =&  \E([1-(m-1)X_n]m^{X_n} {\bf 1}_{\{ X_n\le \ell\}})\\
\ge& \E([1-(m-1)X_n]m^{X_n} {\bf 1}_{\{ X_n\le \lambda n\}})\\
\ge &   \E ([(m-1)X_n-1]m^{X_n} {\bf 1}_{\{ X_n> \lambda n\}})    \\
 \ge&  \tfrac{1}{2}c_{44}.
 \end{align*}
So, by Fact \ref{fact:pivotal}, we get
\begin{equation}\label{e:mS1}
\sum_{k=0}^\infty \mu_0(k)\E(S_n^{(k,\ell)})= \mu_n(\ell)\ge \tfrac{1}{2}c_{44} m^{-\ell}.
\end{equation}
Recall the definition of   $\nu_0(k,m)$ and  $\delta_0(m)$ in \eqref{e:nu_def} and \eqref{e:delta_n}. We observe that
 $m^k\mu_0(k)=\delta_0(m)+m^k\nu_0(k,m)=c_{46}(p_c-p)+\E([(m-1)X_0-1]m^{X_0}{\bf 1}_{\{X_0\ge k+1\}})$. By Lemma \ref{l:sum<un}, we have $\E(S_n^{(k,\ell)})\le c_{55} (k+1)m^{k-\ell}$.  Hence  we get
\begin{align*}
\sum_{k=L}^\infty \mu_0(k)\E(S_n^{(k,\ell)})\le & c_{46}(p_c-p) \sum_{k=L}^\infty  m^{-k} \E(S_n^{(k,\ell)}) \\
&~~~~~~~+ \sum_{k=L}^\infty \E([(m-1)X_0-1]m^{X_0}{\bf 1}_{\{X_0\ge k+1\}})  c_{55} (k+1) m^{-\ell}\\
\le& \frac{c_{46} c_{16} }{n^2}\sum_{k=L}^\infty  m^{-k} \E(S_n^{(k,\ell)})+c_{55} m^{-\ell}(m-1) \E(X_0^3 m^{X_0} {\bf 1}_{\{X_0\ge L+1\}}).
\end{align*}
By Corollary \ref{l:sum_s^{-k}_S_n_k}  and Lemma \ref{l:basic_fact}(iv), we have $\sum_{k=0}^\infty  m^{-k} \E(S_n^{(k,\ell)})\le c_{25} n^2 m^{-\ell}$, which implies
$$
\frac{c_{46} c_{16} }{n^2}\sum_{k=0}^\infty  m^{-k} \E(S_n^{(k,\ell)})\le  c_{46} c_{16}    c_{25}  m^{-\ell} \le \frac{c_{44}}{6} m^{-\ell}.
$$
 By the definition of $L$, we also have
$$c_{55} m^{-\ell}(m-1) \E(X_0^3 m^{X_0} {\bf 1}_{\{X_0\ge L+1\}})\le \frac{c_{44}}{6}m^{-\ell}.$$
Hence
$$
\sum_{k=L}^\infty \mu_0(k)\E(S_n^{(k,\ell)})\le  \frac{c_{44}}{6}m^{-\ell}+\frac{c_{44}}{6}m^{-\ell}=\frac{c_{44} }{3}m^{-\ell}.
$$
Combining the above inequality with \eqref{e:mS1}, we obtain
$$
\sum_{k=0}^{L-1} m^{-k}\E(S_n^{(k,\ell)})\ge \sum_{k=0}^{L-1} \mu_0(k)\E(S_n^{(k,\ell)})\ge \frac{c_{44} }{2}m^{-\ell}-\frac{c_{44} }{3}m^{-\ell}=\frac{c_{44}}{6}m^{-\ell}.
$$
Therefore,
$$
\max_{0\le k<L} \E(S_n^{(k,\ell)})\ge \frac{c_{44}}{12}m^{-\ell}
$$
which completes the proof of the proposition.\qed

\end{document}